\documentclass{amsart}
\usepackage{amsmath,amsthm,amssymb,tikz-cd,todonotes,mathrsfs,stmaryrd, subcaption}
\usepackage{mathtools}
\usepackage{thmtools, thm-restate}
\usetikzlibrary{decorations.pathreplacing,angles,quotes}
\usepackage{url}

\usepackage[toc,page]{appendix}

\theoremstyle{plain}
\newtheorem{thm}{Theorem}[section]
\newtheorem{prop}[thm]{Proposition}
\newtheorem{lem}[thm]{Lemma}

\newtheorem{remark}[thm]{Remark}
\newtheorem{example}[thm]{Example}
\theoremstyle{definition} \newtheorem{definition}[thm]{Definition}

\newtheorem*{theorem*}{Theorem}

\theoremstyle{definition}

\theoremstyle{remark}

\newcommand{\nc}{\newcommand}
\nc{\dmo}{\DeclareMathOperator}

\nc{\B}[1]{\mathbb{#1}}
\nc{\C}[1]{\mathcal{#1}}
\nc{\Sc}[1]{\mathscr{#1}}
\dmo{\sbld}{\preceq_s}
\dmo{\bld}{\preceq}
\dmo{\bldneq}{\prec}
\dmo{\sbldneq}{\prec_s}
\nc{\lb}{\llbracket}
\nc{\rb}{\rrbracket}
\dmo{\Id}{Id}

\newcommand{\R}{\mathbb{R}}

\newcommand{\Z}{\mathbb{Z}}

\newcommand{\zp}{\mathbb{Z}_p}
\newcommand{\zthree}{\mathbb{Z}_3}
\newcommand{\Q}{\mathbb{Q}}
\newcommand{\qp}{\mathbb{Q}_p}
\newcommand{\qthree}{\mathbb{Q}_3}

\newcommand{\N}{\mathbb{N}}

\renewcommand{\mod}[1]{{\ifmmode\text{\rm\ (mod~$#1$)}\else\discretionary{}{}{\hbox{ }}\rm(mod~$#1$)\fi}}

\newcommand{\bs}{\backslash}
\newcommand{\eps}{\varepsilon}

\newcommand{\ball}[1]{\left<#1\right>}
\newcommand{\take}[2]{#1^{(#2)}}

\newcommand{\dq}[1]{\lq\lq{#1}\rq\rq}
\newcommand{\lr}[1]{\left(#1\right)}

\newcommand{\ol}[1]{\overline{#1}}

\newcommand{\ttb}[1]{#1} 
\newcommand{\supp}{\textnormal{supp}}
\newcommand{\dom}{\textnormal{dom}}
\newcommand{\codom}{\textnormal{codom}}
\newcommand{\coltop}{\textnormal{top}}
\newcommand{\colbot}{\textnormal{bot}}

\begin{document}
\title[] {Weakly Mixing Rank One Transformations on the $p$-Adics}

  \author[Furno]{Joanna Furno}
\address[Joanna Furno]{Department of Mathematics and Statistics \\
     University of South Alabama \\ Mobile, AL 36608, USA}
\email{jfurno@southalabama.edu}

 \author[Kaldybayev]{Rauan Kaldybayev}
\address[Rauan Kaldybayev]{ \\
    Department of Mathematics \\
    UC Davis \\ Davis, CA 95616, USA
}

\email{rkald@ucdavis.edu}

\author[Silva]{Cesar E. Silva}
\address[Cesar E. Silva]{Department of Mathematics\\
     Williams College \\ Williamstown, MA 01267, USA}
\email{csilva@williams.edu}


\begin{abstract}  We study examples of continuous rank-one transformations on the $p$-adics that are weakly mixing and not mixing. We use  a version of cutting and stacking on the $p$-adic numbers using $p$-adic balls and use it to construct examples, and in particular obtain analogs on the Chacon map, for which we obtain a continuous invertible version. 
 	
 	 \end{abstract}

\maketitle

\section{Introduction} 
We are interested in constructing and studying the measurable dynamics of rank-one transformations defined on compact subsets of the $p$-adic numbers. There has been a lot of work studying conditions for when  1-Lipschitz measure-preserving transformations on the $p$-adic integers are ergodic \cite{AK09}, but here we are interested in the weakly mixing property. It is known, for example, that $1$-Lipschitz measure-preserving transformations are isometries \cite{AK09}, hence not weakly mixing, in fact they are not even totally ergodic \cite{BS05, AK09}.  In  \cite{WS98}, Woodcock and Smart showed that the polynomial map $ x\to (x^p-x)/p $ defines a measure-preserving Bernoulli, hence weakly mixing, transformation on $\Z_p$, but this map is also mixing and not rank-one, and in fact it is not invertible; other examples of Bernoulli maps on the $p$-adic integers were studied in, e.g., \cite{KLPS09, KLPS11}. Our first goal is to construct weakly mixing and not mixing transformations on compact subsets of the $p$-adic numbers, in the style of Chacon's transformation \cite{Fr70}. Descriptions of Chacon-type maps on the 3-adic numbers were started in joint collaboration by the first and third authors \cite{Fu14}.

Our spaces $(X,\mathcal B,\mu)$ will be compact subsets of the $p$-adics with the Borel sets $\mathcal B$, and $\mu$ will be Haar measure or Haar measure normalized to be a probability measure on $X$; unless mentioned explicitly to the contrary, we will assume $\mu$ is a probability measure. A transformation $T:X\to X$ is {\it measure-preserving} if it is measurable and $\mu(T^{-1}(A)=\mu(A)$ for all measurable sets $A$. We will be largely interested in transformations that are invertible.

\begin{definition}\label{defn:mixing}
    A measure-preserving function or transformation  $T: X \to X$ is \emph{mixing} if
\begin{equation} \label{eq:mixing_defn}
    \lim_{n \to \infty}{ \left( \, \mu(T^{-n}(A)) \cap B) - \mu(A) \, \mu(B) \, \right)} = 0
\end{equation}
for all measurable $A, B \subseteq X$.
\end{definition}
\begin{definition}\label{defn:weakmixing}
     A measure-preserving function $T: X \to X$ is \emph{weakly mixing} if
\begin{equation} \label{eq:weak_mixing_defn}
    \lim_{N \to \infty}{\frac{1}{N} \,\sum_{n=0}^{N-1}{ \left|\mu(T^{-n}(A) \cap B)) - \mu(A) \, \mu(B)\right|}} = 0
\end{equation}
for all measurable $A, B \subseteq X$.
\end{definition}

It is well-known that in the Polish group of probability measure-preserving transformations on a standard space, the weakly mixing transformations form a residual set (Halmos \cite{Ha44m}) and the mixing transformations form a meager set (Rohlin \cite{Ro48}), so  weak mixing and not mixing is a generic property. 
Weakly mixing but not mixing (WMNM) is a property of a function $T$ in a probability space $(X, \mu)$ to \dq{scramble its input, but not too much.} Interestingly, more recently it was shown in Hochman \cite{Ho08}  that the set of weakly mixing homeomorphisms are residual  in the space of homeomorphisms on a Cantor set.
If $T$ is mixing, $T^{-n}(A)$ and $B$ become uncorrelated as $n \to \infty$; if $T$ is weakly mixing, occasional correlations are allowed.  One of the earliest examples of a  WMNM transformation is the Chacon map that appeared in \cite{Fr70}.

There is a relationship on $\Z_p$ between measurable and metric properties, as the metric is used to define the measure. As a simple example, measure-preserving isometries on the $p$-adic integers $\Z_p$ are not totally ergodic \cite{BS05, AK09}, hence not weakly mixing, and hence not  WMNM. The reason is that an isometry maps a $p$-adic ball to another $p$-adic ball of the same radius. A Lipschitz-continuous measure-preserving transformation is one where the number of these smaller balls is bounded (Lemma \ref{lem:lipschitz_iff_bdd_balls}). We ask: how metrically well-behaved can WMNM functions on $\Z_p$ get? For example, does Lipschitz continuity rule out WMNM?

Kingsbery, Levin, Preygel, Silva\ \cite{polybern} defined locally scaling maps on $\Z_p$ and showed that such maps cannot be WMNM (The paper is somewhat more general, working with a non-Archimedean local field $K$.). Let $X$ be a finite union of balls of radius $r$.
A map $T: X \to X$ is \emph{locally scaling} if it satisfies the following metric condition,
\begin{equation}
    |T(x) - T(y)|_p = C(x) \, |x - y|_p
\end{equation}
whenever $|x - y| \le r$, where $r > 0$ is some fixed distance and $C: X \to \R_{\ge 1}$ is called the scaling function. Locally scaling maps include polynomial maps as an important subset. A key insight of \cite{polybern}  was that a locally scaling map is measure-theoretically isomorphic to a Markov shift, where the events correspond to $r$-balls of which $X$ is a finite union. Weak mixing and mixing are equivalent for a Markov shift, e.g., Theorem 1.31 of \cite{Walters}.

Chacon's construction has been generalized to produce a whole class of maps, called rank-one maps \cite{ferenczi1997}. To explore the possibilities of WMNM maps, we specialize to rank-one maps. In Section \ref{sec:p-adic_rank_one}, we define a cutting-and-stacking construction on $\zp$. We define a $p$-adic rank one by balls map as a map that agrees with such a cutting-and-stacking construction and is defined on a compact set that contains the topological boundary points. These boundary points, which we call erratic points, will be important. Through Theorem \ref{thm:bumpy_implies_weak_mixing} and Proposition \ref{prop:bdd_cuts_not_mixing}, we show that $p$-adic rank-one by balls maps constructed with bounded cuts and a certain simple condition, bumpiness, are guaranteed to be WMNM.

A $p$-adic rank-one by balls map $T$ is a local isometry everywhere except, possibly, at its erratic points. As a special case, with no erratic points, $T$ would be a local isometry, and hence not weakly mixing. This echoes the result of \cite{polybern}, since a local isometry can be thought of \footnote{We must note that a locally scaling map in the definition of \cite{polybern}\ requires the domain to be a finite union of $r$-balls, whereas we assume no such condition in the definition of a local isometry.} as a locally scaling map with scaling function $C = 1$. Utilizing the work of Foreman, Gao, Hill, Silva, Weiss\ \cite{foreman2023}, we prove a stronger result: a $p$-adic rank-one by balls map with \emph{finitely many} erratic points is measure-isomorphic to an odometer. Odometers are well-known  not to be weakly mixing.

What about infinitely many erratic points? In Section \ref{sec:cont_chacon}, we construct a WMNM map which is $3$-Lipschitz map on a compact subset of the $3$-adic integers $\Z_3$. This provides a negative answer to the question of whether Lipschitz continuity precludes WMNM on a compact subset of $\Z_p$. The map has infinitely many erratic points; indeed, finitely many erratic points would rule out WMNM as per Theorem \ref{thm:eventually_flat_implies_odometer}. In this section, we also construct a continuous invertible Chacon map. In this context we mention that by the well-known Jewett-Krieger theorem every ergodic measure-preserving transformation on a standard space has a model that is a minimal homeomorphism on a Cantor set, that is also uniquely ergodic, and more recently Danilenko's (C,F)-construction \cite{Da19} has models for rank-one transformations that are minimal homeomorphisms on Cantor sets.

\smallskip

\noindent {\bf Acknowledgments.}
 We are thankful for support from Williams College and the Hagey Family Chair.

{\it AI use declaration.}
We used Claude Sonnet 4.6 to generate the Wolfram Language code for Figure \ref{fig:bump_illust} through a few cycles of editing. We used ChatGPT 6.3 Astra to examine Proposition \ref{prop:cont_chacon_lip_3}, where the continuous Chacon map has a description in terms of many cases. We entered this description into 6.3 Astra and asked it to determine whether the rules defining $T$ are consistent with each other and whether the range is contained in the domain, which resulted in updating one of the rules that was in the definition but missing from the proof. We also asked it to examine the statement of Proposition \ref{prop:cont_chacon_bijective} and no changes were made.

AI assistance was used to perform literature search. 

\section{Arithmetic, topology, and measure of $p$-adic integers}
Let $p\geq 2$ be a prime number. We briefly recall $\Q_p$ and $\zp$, the setting of the present paper. Every nonzero $q\in \Q$ can be written in the form $q=p^k(a/b)$ for some $k \in \mathbb{Z}$ and $a,b \in \N$, where $a$ and $b$ are relatively prime to $p$. Given this expression, we define $\nu_p(q)=k$. Then, the Cauchy completion of $\Q$ with respect to the $p$-adic distance 
\begin{equation}
    |x - y|_p = \begin{cases}
        p^{-\nu_p(x - y)} & \text{ if } x \neq y\\
        0 & \text{ if } x = y
    \end{cases}
\end{equation} 
is called the field of \emph{$p$-adic numbers} and denoted by $\Q_p$. The unit ball centered at $0$ is called the ring of \emph{$p$-adic integers} and denoted by $\zp = \{x \in \qp: |x|\leq 1\}$. In particular, $\Z\subset\zp$. Every element $x \in \Q_p$ has a unique representation of the form
\begin{equation}\label{eq:series_rep}
    x= \sum_{i=k}^\infty x_i p^i, \text{ where } k \in \Z \text{ and } x_i \in \{0,\ldots, p-1\} \text{ for all } i\geq k.
\end{equation}
If $x \in \zp$, we can assume that $k=0$ in Equation (\ref{eq:series_rep}).

For $x \in \Q_p$ and $k \in \Z$, we denote by $\mathcal{B}(x, p^{-k})$ the $p$-adic ball with center $x$ and radius $p^{-k}$,
\begin{equation}
    \mathcal{B}(x, p^{-k}) \coloneqq \{y \in \Q_p: \; |x - y|_p \le p^{-k}\}.
\end{equation}
Thanks to the ultrametric property, $\mathcal{B}(x, p^{-k})$ is topologically both closed and open under the topology induced by the $p$-adic distance. On the sigma-algebra generated by $p$-adic balls $\mathcal{B}(x, p^{-k})$, the \emph{Haar measure} $\mu$ is the translation-invariant measure on $\Q_p$ that is unique up to scaling. Normalized so that $\mu(\zp) = 1$, Haar measure has the property that the measure of a ball is equal to its radius,
\begin{equation} \label{eq:haar_measure_defn}
    \mu\lr{\mathcal{B}(x, p^{-k})} = p^{-k},
\end{equation}
where $x \in \Q_p$ and $k \in \Z$.

\begin{figure}[h]
    \centering
    \includegraphics[width=0.5\linewidth]{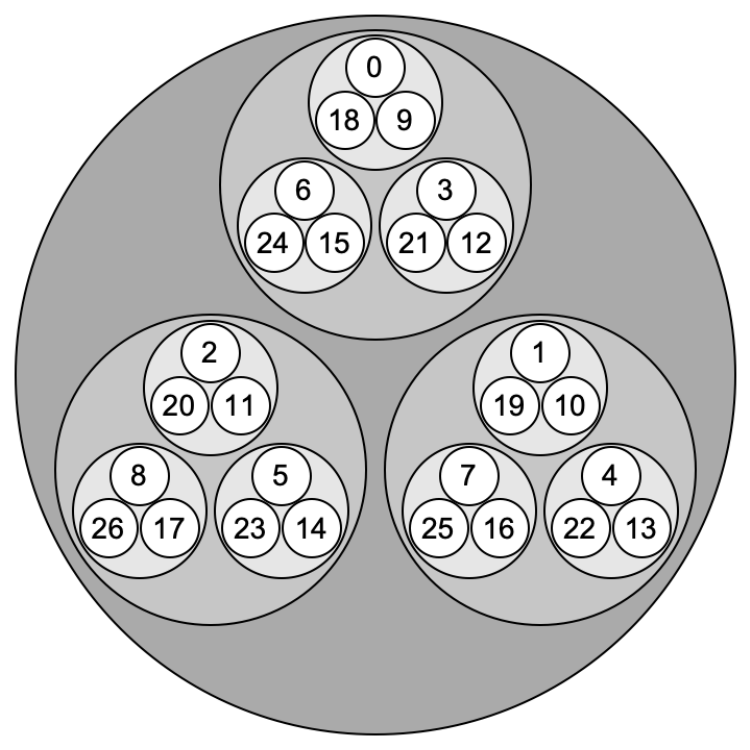}
    \caption{The ring of $p$-adic integers $\Z_p$ can be visualized as a disk. The disk is a disjoint union of $p$ smaller copies of itself, each corresponding to a congruence class modulo $p$. Visually presenting the $p$-adic integers as a disk is inspired by \cite{chapelhill2024, knospe2019}.
    }
    \label{fig:Z_3_disk_illustration}
\end{figure}

When working in $\zp$, we often use strings to represent balls. For a string $s_0, \dots, s_{k-1} \in \{0, \dots, p-1\}$, we denote by $\langle s_0 \dots s_{k-1}\rangle$ the $p$-adic ball consisting of numbers whose first $k$ digits coincide with $s_0, \dots, s_{k-1}$,
\begin{equation}
    \langle s_0 \dots s_{k-1} \rangle \coloneqq \left\{s_0 + s_1 p + \dots + s_{k-1}p^{k-1} + \sum_{i=k}^{\infty}{x_i p^i}: \; x_i \in \{0, \dots, p-1\}\right\}.
\end{equation}
 One can visualize $\Z_p$ as a disk which consists of $p$ smaller copies of itself corresponding to congruence classes modulo $p$, $p \, \Z_p$, $p \Z_p + 1$, \dots, $p \Z_p + p - 1$, and each such sub-disk has yet smaller sub-disks corresponding to congruence classes modulo $p^2$. (Illustrated in Figure \ref{fig:Z_3_disk_illustration} for $p = 3$.) 

\section{$p$-adic Rank One Maps} \label{sec:p-adic_rank_one}
In this section we define on the $p$-adic numbers  a map analogous to Chacon's cutting-and-stacking \cite{Fr70} transformation, and also consider other rank-one constructions. Rank-one transformations are transformations that are well approximated by a sequence of Rokhlin columns (or towers). A {\it{Rokhlin column}} for a transformation $T$ consists of a finite number of disjoint measurable sets $\{I_0,\ldots,I_{n-1}\}$ where $T$ sends $I_j$ to $I_{j+1}$ for $j\in\{0,\ldots,n-2\}$. Typically, rank-one transformations on the real line are constructed by a process of cutting-and-stacking where one inductively constructs a sequence of Rokhlin columns, each column consisting of disjoint intervals, and the process specifies how to subdivide (i.e., cut) the intervals in a column, possibly add additional subintervals, and put them together to obtain the next column. In the measure-preserving case all intervals in a column are of the same length.   Since the cutting-and-stacking construction for the Chacon map involves subdividing the intervals into three subintervals, a natural choice is to work in $\Z_3$ for this transformation, but the ideas can be extended to study more general cutting-and-stacking constructions. 

\subsection{Column maps}
We follow the rank-one cutting-and-stacking notation in \cite{Fr70, Si08}.

\begin{definition}[Column] \label{defn:column}
Fix integers $n \ge 2$ and $l \ge 1$. A \emph{column} $t$ of \emph{height} $h(t) = n$ and \emph{width} $w(t) = p^{-l}$ is an ordered tuple
\begin{equation*}
    t = (\take{t}{0}, \dots, \take{t}{n-1}),
\end{equation*}
where each $\take{t}{i} \subseteq \Z_p$ is a $p$-adic ball of radius $p^{-l}$. We require the open balls to be disjoint,
\begin{equation*}
    \take{t}{i} \cap \take{t}{j} = 0\quad\quad \forall i \ne j.
\end{equation*}
We call $\take{t}{i}$ the $i$-th \emph{level} of $t$.
\end{definition}

We often represent columns as tuples of strings in the alphabet $0, \dots, p-1$. 
For each string $s=s_0 \dots s_{l-1}$  in the alphabet $\{0, \dots, p-1\}$, let $\langle s \rangle$ to be the $p$-adic ball
\begin{equation} \label{eq:ball_from_string}
    \langle s \rangle \coloneqq \left( s_0 + \dots + s_{l-1}p^{l-1} \right) + p^l \, \Z_p.
\end{equation}
For the sake of conciseness, we write $(01, 21, 12)$ for the column $(\langle 01 \rangle, \langle21\rangle, \langle 12\rangle)$.
In addition, a column defines a column map.
\begin{definition}[Column map] \label{defn:column_map}
Let $t$ be a column of height $h$ and width $p^{-l}$. For each $\take{t}{i}$, there is a unique integer $0 \le a_i < p^l$ such that $\take{t}{i} = a_i + p^l \, \Z_p$. We regard $t$ as a map that sends $x \in \take{t}{i}$ to $\take{t}{i+1}$ by a translation by $a_{i+1} - a_i$,
\begin{align*} \begin{split}
    x &\;\mapsto\; x + (a_{i+1} - a_i).
\end{split} \end{align*}
We call the union of all $\take{t}{i}$ the \emph{support} of $t$ and denote it by $\supp(t)$,
\begin{equation}\label{eq:column_supp}
    \supp(t) \coloneqq \take{t}{0} \sqcup \dots \sqcup \take{t}{n-1}.
\end{equation}
The domain of the map $t$ is $\dom(t) = \supp(t) \;\bs\; \take{t}{n-1}$, the union of all balls but the last one. The codomain is the union of all balls but the zeroth one.
\end{definition}

\begin{remark}
Since the balls $\take{t}{i}$ are disjoint and have the same radius, the column map is measure-preserving.
\end{remark}

For example, the column $(01, 21, 12)$ in $\zthree$ defines the map that sends $\ball{01}$ to $\ball{21}$ and $\ball{21}$ to $\ball{12}$ by adding 2. 

\begin{figure}
    \centering
    \includegraphics[width=0.5\linewidth]{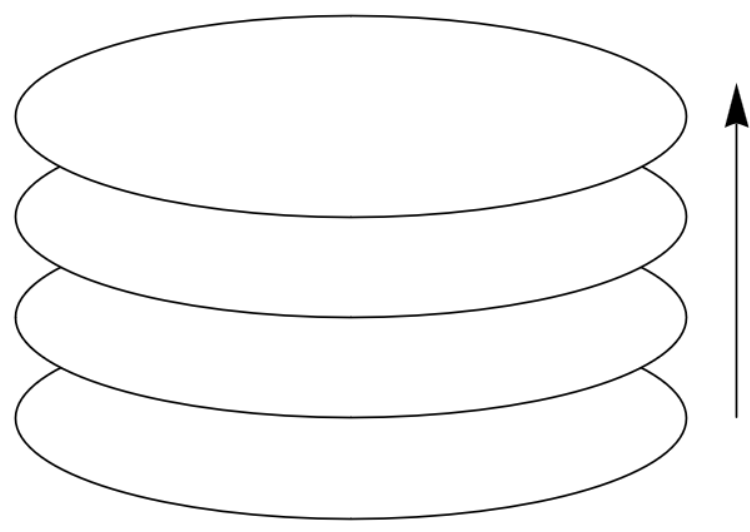}
    \caption{A column of height $4$, pictured as four $p$-adic balls stacked on top of each other. Each ball is sent to the one above it by a translation.}
    \label{fig:column_illustration}
\end{figure}

Pictorially, we imagine a column $t = (\take{t}{0}, \dots, \take{t}{n-1})$ as the $p$-adic balls $\take{t}{i}$ stacked on top of each other (Figure \ref{fig:column_illustration}), each ball sent to the next one by the column map. For any $k \ge 1$, a $p$-adic ball $B$ can be partitioned as
\begin{equation}
    B = \bigsqcup_{i=0}^{p^k-1}{(p^k \, B + i)}.
\end{equation}
If $B$ is a level of the column $t$, this provides a natural implementation of the cutting and stacking procedure.

\begin{figure}
    \centering
    \includegraphics[width=0.7\linewidth]{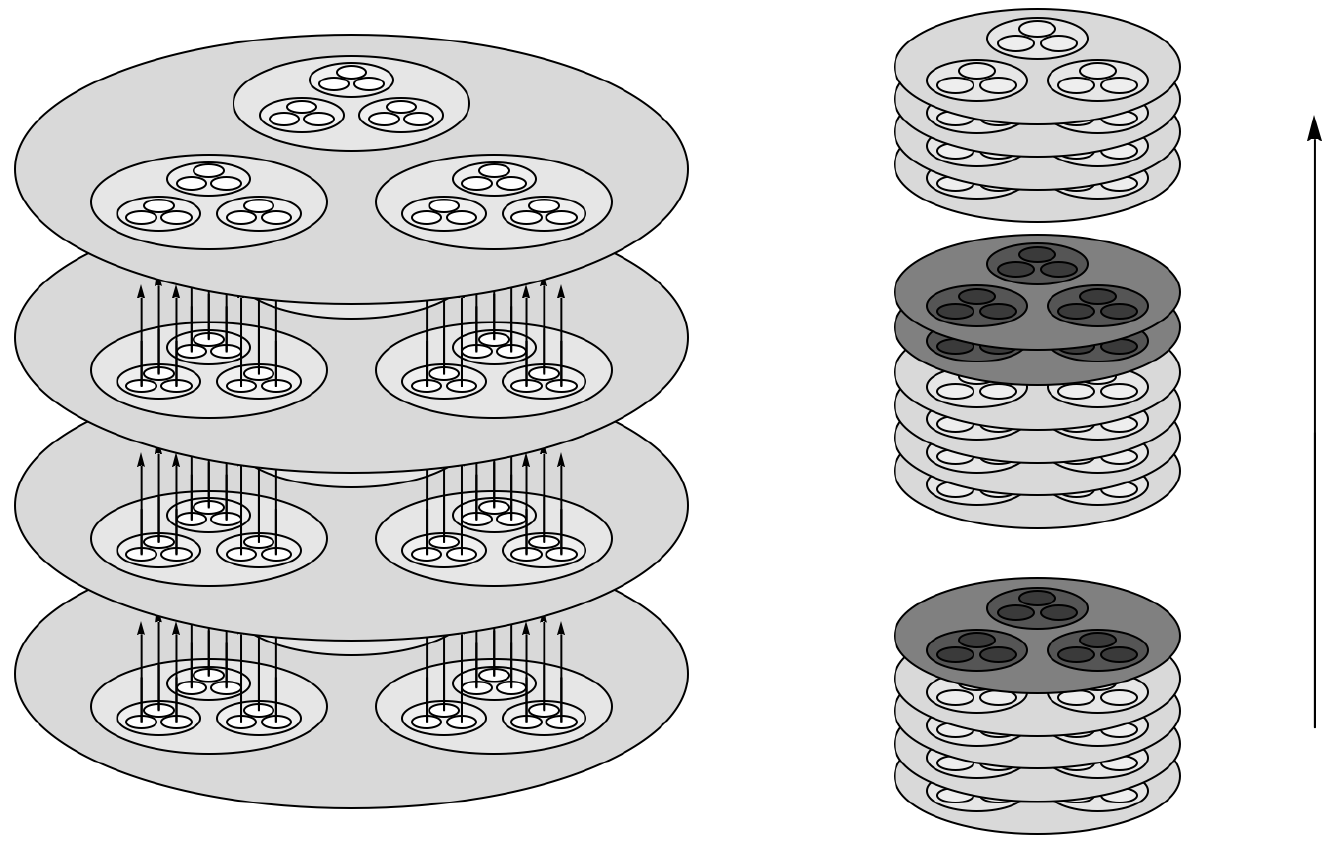}
    \caption{Each level of a column is a $p$-adic ball. Splitting up each ball into smaller balls, we see that a column $t$ can be cut into a collection of thinner columns $t[s]$ of the same radius. In $\Z_3$, $t$ can be cut, for example, into $t[0]$, $t[1]$, and $t[2]$. These subcolumns can later be stacked to produce a taller column. Stacking may also employ additional levels called spacers (shown in darker gray). }
    \label{fig:cutting_and_stacking_illustration}
\end{figure}

\begin{definition}[Cutting and stacking] \label{defn:cutting_and_stacking}
For a column $t = (\take{t}{0}, \dots, \take{t}{n-1})$ and a string $s = s_0 \dots s_{k-1}$ with $s_i \in \{0, \dots, p-1\}$, where the $i$-th level $\take{t}{i} = \langle a^i \rangle$ is the $p$-adic ball corresponding to a string $a^i$, define the \emph{slice} $t[s]$ as the column
\begin{equation}
    t[s] = (\langle a^0 s \rangle, \;\dots,\; \langle a^{n-1} s \rangle)
\end{equation}
consisting of the levels of $t$ but \emph{cut} in a way determined by $s$. Here, $a^i s$ represents the concatenation of these two strings. If $t_1$ and $t_2$ are columns of the same width, we define their \emph{stacking} $t_1 + t_2$ as
\begin{equation*}
    t_1 + t_2 \coloneqq (\take{t_1}{0}, \dots, \take{t_1}{n-1}, \take{t_2}{0}, \dots, \take{t_2}{m-1}).
\end{equation*}
Here, $n$ and $m$ are the heights of $t_1$ and $t_2$, respectively.
\end{definition}

The column map $t_1 + t_2$ extends $t_1$ and $t_2$, and $t[s]$ is a restriction of $t$ (extension is defined more precisely in Definition \ref{defn:column_extension}). Moreover, if $s_1, \dots, s_k$ are a permutation of the strings $\{0, \dots, p-1\}^k$, then the column $t' = t[s_1] + \dots + t[s_k]$ extends $t$. This is the familiar \emph{cutting and stacking} construction. Of course, in addition to stacking slices of $t$, we may add extra levels called \emph{spacers}. This is illustrated pictorially in Figure \ref{fig:cutting_and_stacking_illustration}.

In the rest of this subsection, as well as in Subsection \ref{subsec:chacon_as_tower}, we proceed to give some examples of cutting and stacking. In each example, we recursively construct a sequence of columns $(t_n)$ that are compatible with each other and ultimately define some map in the limit $n \to \infty$; the notions of compatibility and convergence are made precise in Subsection \ref{subsec:conv_col_seq}. We modify the usual notion of a rank-one map \cite{Si08} by adding topological considerations; in particular, the domain is taken to be the topological closure of the union of $\dom(t_n)$. An admissible map for a convergent column sequence is any map which is defined on the topological closure and agrees with the column sequence on $\dom(t_n)$. If a map is admissible for some convergent column sequence, then it is a $p$-adic rank-one by balls maps.

Recall that we will often omit triangular brackets in the columns for brevity, so that, for example, $10$ stands for the $3$-adic ball $\langle 10 \rangle$.

\begin{figure}
    \centering
    \includegraphics[width=0.8\linewidth]{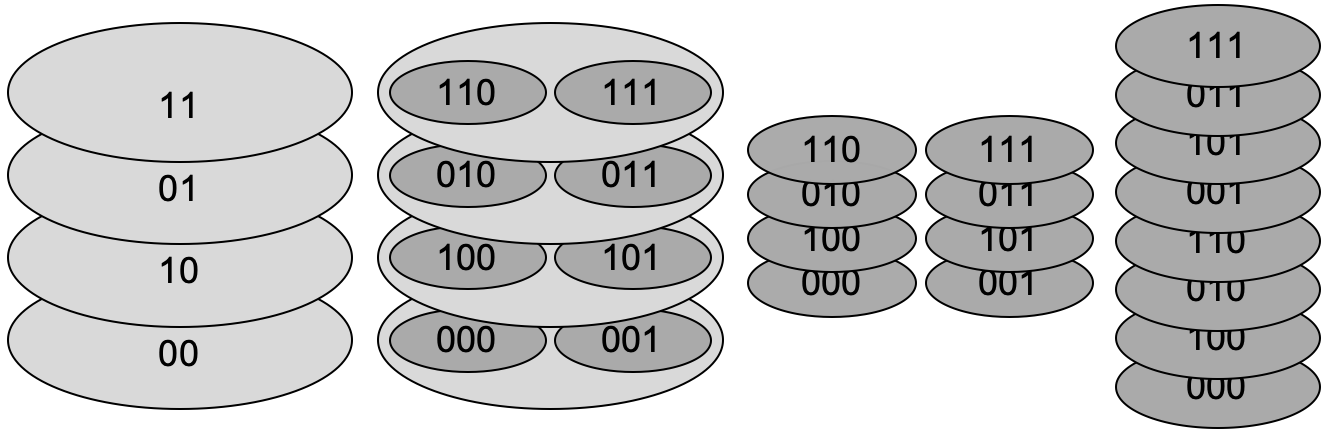}
    \caption{One step of the cutting and stacking procedure from Example \ref{example:odometer_from_stacking}. The column $t_3 = (000, \dots,  111 )$ is obtained from $t_2 = (00, \dots,  11 )$ by cutting and stacking. The first image depicts the column $t_2$. The second and third images illustrates that inside $t_2$, we can identify two columns $t_2[0] = ( 000, \dots, 110)$ and $t_2[1] = (001 , \dots, 111)$. The fourth image illustrates that $t_2[0]$ and $t_2[1]$ can be stacked together to produce $t_2[0] + t_2[1] = t_3$. This cutting and stacking process is repeated inductively to obtain $t_n$ for any $n$.}
    \label{fig:adding_map_stacking}
\end{figure}

\begin{example}[Adding map $x \mapsto x + 1$] \label{example:odometer_from_stacking}
Consider a sequence of columns defined inductively as follows. The zeroth column, $t_0$, is said to be $(\Z_p)$, the tuple having the entire space $\Z_p$ as its one element. The $(n+1)$-th column is defined as by cutting the $n$-th column and stacking with no spacers in the following order,
\begin{equation*}
    t_{n+1} \coloneqq t_n[0] + t_n[1] + \dots + t_n[p-1].
\end{equation*}
For example, when $p = 2$, the first and second columns are
\begin{align*} \begin{split}
    t_1 &= ( 0 ,  1 ),\\
    t_2 &= ( 0 0 ,  1 0 ,  0 1 ,  1 1 ).
\end{split} \end{align*}
The cutting and stacking procedure for obtaining $t_3 = ( 000 , \dots,  111 )$ from $t_2$ is illustrated in Figure \ref{fig:adding_map_stacking}. One can verify that $t_n$ is the restriction of the adding map $x \mapsto x + 1$ to a domain that grows ever larger as $n$ increases. In a sense that we will specify in Subsection \ref{subsec:conv_col_seq}, the limit of $t_n$ as $n \to \infty$ is $x \mapsto x + 1$.
\end{example}
\begin{remark}[Cutting and stacking constructions are not unique] The adding map $x \mapsto x + 1$ can be obtained with spacers added; see Example \ref{example:odometer_with_spacers}.
\end{remark}
\begin{remark}
Stacking the columns in a different order produces a map that is measure-theoretically isomorphic but might have different topological properties. For example, the new map may not be continuous.
\end{remark}

\begin{example}[Non-continuous Chacon transformation] \label{example:chacon_freshman}
The following inductively defined sequence of column maps implements a version of the Chacon map \cite{Ch69} that cannot be continuously extended to $\Z_p$. The first column $t_1$ has one level, namely the ball $\langle 0 \rangle = 3 \, \Z_3$. The subsequent columns $t_{n+1}$ are defined by trisecting $t_n$ and stacking the subcolumns, together with a spacer $\langle 2^n 0\rangle$ inserted after the second subcolumn:
\begin{align*} \begin{split}
	& t_1 = ( 0),\\
	& t_{n+1} = t_n[0] + t_n[1] + (2^n 0) + t_n[2].
\end{split} \end{align*}
The first few $t_n$'s are:
\begin{align*} \begin{split}
	t_1 = (& 0),\\
	t_2 = (& 00, 01, 20, 02),\\
	t_3 = (& 000, 010, 200, 020,\\
			& 001, 011, 201, 021,\\
			& 220,\\
			& 002, 012, 202, 022),\\
	t_4 = (& 0000, 0100, 2000, 0200, 0010, 0110, 2010, 0210, 2200, 0020, 0120, 2020, 0220,\\
			& 0001, 0101, 2001, 0201, 0011, 0111, 2011, 0211, 2201, 0021, 0121, 2021, 0221,\\
			& 2220,\\
			& 0002, 0102, 2002, 0202, 0012, 0112, 2012, 0212, 2202, 0022, 0122, 2022, 0222).
\end{split} \end{align*}
 One can see that the column maps $t_n$ seem to converge as $n \to \infty$; the precise sense in which this holds is stated in Subsection \ref{subsec:conv_col_seq}. Any resulting limit map (what we will call an admissible map) is not continuous at $-1/3 = 0222\ldots \in \Z_p$, since $02^n0$ gets mapped to $0^{n+1} 1$ but $02^n1$ gets mapped to $2^{n+1}0$.

The weak-mixing but not mixing (WMNM) property of this map can be established using theorems from future sections. The map is bumpy (Definition \ref{defn:bumpy_map}) because we insert one spacer after one of the subcolumns and zero spacers after the others. By Theorem \ref{thm:bumpy_implies_weak_mixing}, it is weak-mixing. At the same time, the cutting factor at each stacking is $3$, which is bounded, so the map is not strongly mixing according to Proposition \ref{prop:bdd_cuts_not_mixing}.
\end{example}

\subsection{Other representations of the Chacon map} \label{subsec:chacon_as_tower}
As an aside, we mention that the Chacon map from Example \ref{example:chacon_freshman} can also be represented as a tower over $T_1: \Z_3
\rightarrow \Z_3$. For example, as a tower over $T_1$
with the height function
\begin{equation*}
	h(x) = 
	\begin{cases}
		1 & \text{if } x = \overline{2^k 1 \sigma} \text{ for some } k \geq 0 \text{ and infinite ternary string } \sigma , \\
		0 & \text{otherwise.}
	\end{cases}
\end{equation*} 
The representation of the Chacon map in terms of $T_1$ on $\Z_3$
can be useful for studying its ergodic properties. 
This section gives two possible representations of the Chacon map
as a $p$-adic transformation. Unlike the tower representation, these
representations are defined as transformations on a subset of $\qthree$, 
without resorting to towers. Since these representations act on a subset of $\qthree$,
perhaps more of the algebraic structure of the $p$-adic numbers can be used
with these representations to explore the ergodic properties of the 
Chacon map.

\begin{example}[Chacon with spacers in $\Q_p$] \label{example:Qp_Chacon}
For the first representation $C_1$, we use elements of $\qthree \backslash \zthree$
to play the role of the second level of the tower. 
We let 
\begin{equation*}
	S =  \left\{\frac{1}{3} +  \overline{2^k 1 \sigma}: k \geq 0, \sigma \text{ an infinite ternary string} \right\}.
\end{equation*} 
In coordinates,
we define $C_1: \zthree \cup S \rightarrow \zthree \cup S$ by
\begin{equation*}
	C_1(x) = 
		\begin{cases}		
			1/3+x & \text{if } x = \overline{2^k 1 \sigma} \text{ for some } k \geq 0 \text{ and infinite ternary string } \sigma \\
			T_1(x-1/3) & \text{if } x \in S \\
			T_1(x) & \text{otherwise.}\\
		\end{cases}
\end{equation*} 
\end{example}

While $C_1$ may be a useful representation, we would also like a representation
that is an automorphism on $\zthree$. This can be done by using the isomorphism
$\varphi: \zthree \rightarrow [0,1]$ defined by
\begin{equation*}
	\varphi \left(\sum_{i=0}^{\infty}x_i 3^i \right) = 
		\sum_{i=0}^{\infty} \frac{x_i}{3^{i+1}}.
\end{equation*}
This map is a measure-theoretic isomorphism from
$\zthree$ with Haar measure to $[0,1]$ with Lebesgue measure. 

\begin{example}[Chacon via isomorphism] \label{example:isomorphism_Chacon}
    Let $\bar{C}$ be the standard Chacon map on $[0,1]$.
We define $C_2: \zthree \rightarrow \zthree$
by $C_2(x) = \varphi^{-1} \circ \bar{C} \circ \varphi(x)$.
If we use two columns, then we can express the map $C_2$ in the following way:
\begin{align*}
    s_0 & = (0)\\
    t_0 & = (1) \\
    s_{n+1} &= s_n[0]+ s_n[2]+ (2^{n+1} 0)+ t_n[1]\\
    t_{n+1} &= s_n[1]+t_n[0] + (2^{n+1}1) + t_n[2].
\end{align*}

This representation is also not continuous. For example, we can use induction to show that $t_n^{h(n)} = 12^{n-1}$ for all $n \geq 1$. It then follows from the inductive definition of the columns that $s_n^{h(n)} = 12^{n-2}1$ for all $n \geq 2$. From this, it follows again from the inductive definition that $\ball{s_{n+1}^{2h(n)}} = \ball{12^{n-2}12}$ maps to $\ball{s_{n+1}^{2h(n)+1}} = \ball{2^{n}1}$ and $\ball{t_{n+1}^{h(n)}} = \ball{12^{n-2}11}$ maps to $\ball{t_{n+1}^{h(n)+1}} = \ball{12^{n-1}10}$ for all $n \geq 2$. More specifically, we have the sequences $\overline{12^{n-2}120^\infty}$ and $\overline{12^{n-2}110^\infty}$ that converge to $\overline{12^\infty}$, but $C_2(\overline{12^{n-2}120^\infty}) = \overline{2^n10^\infty}$ and $C_2(\overline{12^{n-2}110^\infty})=\overline{12^{n-1}10^\infty}$ converge to $\overline{2^\infty}$ and $\overline{12^{\infty}}$, respectively. Thus, the map is not continuous. Indeed, $\varphi$ is bijective only on a full measure set of $\zthree$, not on all of $\zthree$, so there are some choices to be made to define $\varphi^{-1}$ on a set of measure 0. The argument shows that it is not possible to make those choices so that $C_2$ is continuous.
\end{example}

Examples \ref{example:chacon_freshman}, \ref{example:Qp_Chacon}, and \ref{example:isomorphism_Chacon} are all measure-theoretically isomorphic to the Chacon map. The main difference is that they are scaled to different sizes in $\mathbb{Q}_3$.

\subsection{Convergent column sequences and their $p$-adic rank-one by balls maps} \label{subsec:conv_col_seq}
Consider a sequence of columns $(t_n)$ that are compatible with each other, in a sense we make precise in Definition \ref{defn:column_extension}. Naively, one is tempted to define a limiting map $T$ as the function
\begin{equation*}
    T: \bigcup_{n=0}^{\infty}{\dom(t_n)} \to \bigcup_{n=0}^{\infty}{\codom(t_n)}
\end{equation*}
that sends $x \in \dom(t_n)$ to $t_n(x)$. The domain and range of $T$, however, would generally not be equal, and compositions like $T^2$, $T^3$, etc., would not be well-defined. One could then restrict $T$ to a subset $X$ such that $T X \subseteq X$. To work over a compact subset of $\Z_p$, we take a different route. We define $T$ on the topological closure of $\bigcup_{n=0}^{\infty}{\dom(t_n)}$. Provided that the columns get progressively thinner as $n \to \infty$, the domain of $T$ then equals its range, stated and proved more precisely in Lemma \ref{lem:top_closures_equal}. The columns of $t_n$ determine $T$ everywhere except the closure points $\ol{\bigcup_{n=0}^{\infty}{\dom(t_n)}} \,\bs\, \bigcup_{n=0}^{\infty}{\dom(t_n)}$, which we call the forward erratic set in Definition \ref{defn:erratic_set}. The erratic set quantifies how much $T$ extends the column maps $t_n$, and it will be very important in classifying $p$-adic rank-one by balls maps.

We wish to construct rank-one maps from columns by cutting and stacking. In Definition \ref{defn:column_extension}, we specify what it means for two columns $s$ and $t$ to be compatible with one another, so that they may be used in the construction of a rank-one map. Condition 2 of Definition \ref{defn:column_extension} comes from the usual definition of a rank-one map, where the bottom of each subsequent column is required to be contained in the bottom of the preceding one \cite{foreman2023}. Maps resulting from cutting and stacking (Definition \ref{defn:cutting_and_stacking}) are an important example.

\begin{definition} \label{defn:column_extension}
Let $s$ and $t$ be columns. We say that $s$ \emph{extends} $t$ and write $s \ge t$ if both of the following conditions hold:
\begin{enumerate}
    \item[1.] The column map $s$ extends the column map $t$. That is, $\dom(s) \supseteq \dom(t)$ and $s(x) = t(x)$ whenever $x \in \dom(t)$.
    \item[2.] The bottom of $s$ is contained in the bottom of $t$, $\colbot(s) \subseteq \colbot(t)$.
\end{enumerate}
\end{definition}

\begin{definition}[Convergent column sequence] \label{defn:conv_col_seq}
A sequence of columns $(t_n)_{n \ge 0} = (t_0, t_1, \dots)$ is called a \emph{convergent column sequence} if $t_{n + 1} \ge t_n$ for all $n$ and, additionally, if $\lim_{n \to \infty}{w(t_n)} = 0$. 
\end{definition}

\begin{lem}[Support of a column sequence] \label{lem:top_closures_equal}
If $t = (t_n)$ is a convergent column sequence, there is the following equality of topological closures of subsets of $\Z_p$:
\begin{equation*}
    \overline{\bigcup_{n=0}^{\infty}{\dom(t_n)}} = \overline{\bigcup_{n=0}^{\infty}{\codom(t_n)}} = \overline{\bigcup_{n=0}^{\infty}{\supp(t_n)}}.
\end{equation*}
\end{lem}

\begin{definition}[Support of a column sequence]
    This closure, a compact subset of $\Z_p$, is called the \emph{support} of $(t_n)$ and denoted by $\supp(t)$. This notation overlaps with the definition of the support of a column in Equation (\ref{eq:column_supp}) in Definition \ref{defn:column_map}. Context should make the appropriate meaning clear.
\end{definition}

\begin{proof}
Since $\supp(t_{n+1}) \supseteq \supp(t_n)$, every point $x$ in the closure of the union of the supports can be written as $x = \lim_{n \to \infty}{x_n}$, where $(x_n)$ is some sequence with $x_n \in \supp(t_n)$ for every $n \in \N$. Construct a sequence $y_n \in \bigcup_{n=0}^{\infty}{\dom(t_n)}$ as follows. If $x_n \in \dom(t_n)$, let $y_n = x_n$. Otherwise, it must be that $x_n \in \coltop(t_n)$ is in the top level of $t_n$. Let $m \ge n$ be such that $w(t_m) < w(t_n)$. We may write $\coltop(t_n)$ as a disjoint union of $w(t_n) / w(t_m)$ levels of $t_m$. Since the disjoint union involves more than one level of $t_m$, at least one has to not be the top level -- so $\coltop(t_n) \cap \dom(t_m) \supseteq \take{t_m}{i}$. We now let $y_n \in \take{t_m}{i}$ be any point in $\take{t_m}{i}$. In either case, we have the relation
\begin{equation*}
    |y_n - x_n|_p \le w(t_n).
\end{equation*}
Since $w(t_n) \to 0$, we conclude that $(x_n)$ and $(y_n)$ converge to the same point $x$. This proves that $x = \lim{y_n}$ lies in the closure of the union of the domains $\dom(t_n)$. The proof for $\codom(t_n)$ proceeds the same way.
\end{proof}

An important definition is that of forward and backwards erratic sets $H_+, H_-$. These sets are the closure points of $\bigcup{\dom(t_n)}$ and $\bigcup{\codom(t_n)}$, respectively. If a map $T$ agrees with $t_n$ on their individual domains, and if $T$ is continuous, then the value of $T$ on the erratic set is also determined by $t_n$ (Proposition \ref{prop:cont_T_unique}).

\begin{definition}[Erratic set] \label{defn:erratic_set}
Let $t = (t_n)$ be a convergent column sequence. The \emph{forward erratic set} $H^+$ and the \emph{backwards erratic set} $H^-$ are defined as
\begin{align*} \begin{split}
    H^+ &\coloneqq \supp(t) \; \bs \; \bigcup_{n=0}^{\infty}{\dom(t_n)},\\
    H^- &\coloneqq \supp(t) \; \bs \; \bigcup_{n=0}^{\infty}{\codom(t_n)}.
\end{split} \end{align*}
The forward erratic set consists of points that were added to the domains of $t_n$, and the backwards erratic set consists of points that were added to the codomains. Thus, these sets quantify how much taking the topological closure expands the domains and ranges of the column maps $t_n$.
\end{definition}

We define an admissible map of a column sequence as a way to extend the column maps $t_n$ to $\supp(t)$. A somewhat stricter definition, $p$-adic rank-one by balls, requires that the erratic sets $H^\pm$ have Haar measure zero, ensuring that the measurable dynamics of $T$ is the \dq{limit} of the dynamics of $t_n$. Specifically, Lemmas \ref{lemma:approx_by_column_balls} and \ref{lemma:pairwise_approx_by_col_levels} prove that arbitrary sets of positive measure can be approximated by levels of the columns $t_n$. We use these technical results in Theorem \ref{thm:bumpy_implies_weak_mixing} to show that bumpiness, a property that we define on the level of cutting and stacking, implies that the map is weakly mixing.

\begin{definition}[Admissible map]  \label{defn:admissible_map} 
If $t = (t_n)$ is a convergent column sequence and
\begin{equation*}
    T: \supp(t) \to \supp(t)
\end{equation*}
is any map (not necessarily continuous) such that $T(x) = t_n(x)$ whenever $x \in \dom(t_n)$, we say that $T$ is an \emph{admissible map} for the column sequence $t$.
\end{definition}

\begin{definition}[$p$-adic rank-one by balls maps]
For a map $T$ on $X \subseteq \qp$, if there exists a convergent column sequence $t = (t_n)$ with zero-measure erratic sets $\mu(H^+) = \mu(H^-) = 0$ such that $X = \supp(t)$ and $T$ is an admissible map for $t$, we say that $T$ is a \emph{$p$-adic rank-one by balls map}.
\end{definition}

\begin{remark}
    The equality of $\mu(H^+) = \mu(H^-)$ follows from Proposition \ref{prop:alpha_beta}, which states that the sets differ by at most two points.
\end{remark}

In general, a single convergent column sequence can have multiple admissible $p$-adic rank-one by balls maps. If $T$ is required to be continuous, Proposition \ref{prop:cont_T_unique} shows that there can be at most one continuous $p$-adic rank-one by balls map for a given convergent column sequence. In Subsection \ref{subsec:topology_of_cont_maps}, we dive deeper into the topology of such maps and show, for example, in Proposition \ref{prop:T_on_erratic set} that $T$ restricts to a surjection $T: H^+ \to H^-$.

\begin{prop}[Uniqueness] \label{prop:cont_T_unique}
Let $t = (t_n)$ be a convergent column sequence. If there exists a $p$-adic rank-one by balls map $T$ that is continuous, then $T$ is the only such map.
\end{prop}
\begin{proof}
A continuous $p$-adic rank-one by balls map $T$, if it exists, is a map on the topological closure of $A = \bigcup_{n=0}^{\infty}{\dom(t_n)}$ that agrees with $t_n$ on $\dom(t_n)$, for all $n$. The value of $T$ on the boundary $x \in \overline{A} \, \bs \, A$ is determined by $T(x) = \lim_{n \to \infty}{t_n(x_n)}$, where $x_n \in \dom(t_n)$ is a sequence converging to $x$.
\end{proof}

\section{Isomorphism to an odometer} \label{sec:isom_to_odometer}

Our first result in this section is that if a $p$-adic rank-one by balls map is continuous and has a finite erratic set, it has to be eventually flat. Informally, $T$ is eventually flat if, after sufficiently many cutting and stacking iterations, each subsequent stacking goes by inserting $k$ spacers after every subcolumn but the last one. Zero spacers are inserted after the last subcolumn.  This means that continuity forces a $p$-adic rank-one by balls map to be \dq{trivial,} unless the map has an infinite erratic set. Cases with an infinite erratic set are explored in Sections \ref{sec:cont_chacon} and \ref{sec:uncountable}.

\begin{restatable*}[Continuous with finite $H^+$ implies eventually flat]{thm}{contFiniteHThenEventuallyFlat}
\label{thm:cont_finite_H_then_eventually_flat}
If $T$ is a $p$-adic rank-one by balls map with a finite erratic set, and if $T$ is continuous, then $T$ is eventually flat.
\end{restatable*}

The sense in which eventually flat maps are trivial is made precise by Theorem \ref{thm:eventually_flat_implies_odometer}, which proves isomorphism to an odometer map.

\begin{restatable*}{thm}{eventuallyFlatImpliesOdometer}
\label{thm:eventually_flat_implies_odometer}
If $T$ is a $p$-adic rank-one by balls map that is eventually flat, then it is isomorphic to an odometer.
\end{restatable*}

The technical approach we take is as follows. Recall that the support $\supp(T)$ of a $p$-adic rank-one map is the topological closure of $\bigcup_n{\supp(t_n)}$. The latter set is not, in general, closed, so $\supp(T)$ includes some closure points. In Subsection \ref{subsec:topology_of_cont_maps}, we show that continuity places strong restrictions on how $T$ acts on the set of closure points. When the set of closure points is finite, this is sufficient to prove the eventually-flat property. That eventually-flat implies isomorphism to an odometer is proved using the notion of incidence sets of Foreman et.\ al.

\subsection{Eventually Flat Definition and Examples}\label{subsec:eventually_flat}

We define a convergent column sequence to be eventually flat if it results from cutting and stacking where the number of spacers after every subcolumn but the last one eventually stabilizes to a constant $k$. Adding the same number of spacers everywhere creates no relative delay between the subcolumns.

\begin{definition}[Eventually flat] \label{defn:eventually_flat}
A $p$-adic rank-one by balls map $T$ is said to be \emph{eventually flat} with a \emph{settling number} $\mathcal{N}$ and an \emph{eventual spacer number} $k$ if there exists a convergent column sequence $(t_n)$ such that $T$ is an admissible map for this sequence and such that for all $n \ge \mathcal{N}$,
\begin{equation*}
    T^{k+1} \, \coltop(t_n) \subseteq \colbot(t_n) \quad \text{and} \quad \coltop(t_{n+1}) \subseteq \coltop(t_n).
\end{equation*}
For convenience, we also require $\mathcal{N}$ to be large enough that $h(t_\mathcal{N}) > k$.
\end{definition}

\begin{remark}
    The settling number and eventual spacer number are not required to be minimal and are not unique. A single map $T$ can be an admissible map for two different column sequences. For example, compare the settling numbers and eventual spacer numbers in Example \ref{example:odometer_from_stacking} and Example \ref{example:odometer_with_spacers}.
\end{remark}

\begin{example} \label{example:no_spacers_means_eventually_flat}
If a cutting and stacking construction utilizes no spacers, then $T \, \coltop(t_n) \subseteq \colbot(t_n)$ and $\coltop(t_{n+1}) \subseteq \coltop(t_n)$, so any admissible map for such a sequence is eventually flat with $k = 0$.
\end{example}

Next, we give some continuous and discontinuous examples with finite erratic sets. Example \ref{example:odometer_with_spacers} illustrates an eventually flat map that is an odometer and continuous. Compare with Example \ref{example:odometer_from_stacking}.

\begin{example}[Adding map $x \mapsto x + 1$, with spacers] \label{example:odometer_with_spacers}
Instead of starting with $\zp$, as in Example \ref{example:odometer_from_stacking}, we start with a smaller ball and use the rest of $\zp$ as spacers. Consider a sequence of columns defined inductively as follows:
\begin{align*}
    t_0 & = (0)\\
    t_{n+1} &\coloneqq t_n[0] + (1(p-1)^n0,\ldots, (p-1)(p-1)^n 0) \\
    &  \ \ \ \ \  + t_n[1] + (1(p-1)^n1,\ldots, (p-1)(p-1)^n1) + \cdots\\ 
    &  \ \ \ \ \  + t_n[p-2] + (1(p-1)^n(p-2),\ldots, (p-1)(p-1)^n(p-2)) + t_n[p-1]
\end{align*}
for $n \geq 0$. This map is eventually flat with $k = p-1$.
For example, when $p = 3$, the first and second columns are
\begin{align*} 
    t_1 &= (00,10,20,01,11,21,02),\\
    t_2 &= (000,100,200,010,110,210,020,\\
    & 120,220,\\
    &001,101,201,011,111,211,021,\\
    &121,221,\\
    & 002,102,202,012,112,212,022).
\end{align*}

Using induction, it is possible to show that $\coltop(t_n) = \langle0(p-1)^n \rangle$ for every integer $n \geq 0$. Then, if $t_n$ agrees with $x \mapsto x+1$ for some integer $n \geq 0$, then a brief inspection verifies that $t_{n+1}$ agrees with $x \mapsto x+1$. The unique continuous admissible map $T$ for the column sequence $(t_n)$ acts on the erratic set by $\alpha = \overline{0(p-1)^\infty} \mapsto \overline{1(p-1)^\infty} \mapsto \cdots \mapsto \overline{(p-1)(p-1)^\infty} \mapsto \beta = \overline{0^\infty}$, which again agrees with $x \mapsto x+1$.
\end{example}

If we stack the spacers in a different order, we get an eventually flat map that is not continuous.
\begin{example}[Eventually flat does not imply continuous] \label{example:flat_not_continuous}
For $p \geq 3$, consider a sequence of columns defined inductively as follows:
\begin{align*}
    t_0 & = (0)\\
    t_{n+1} &\coloneqq t_n[0] + (1(p-1)^n0,\ldots, 1(p-1)^n (p-2)) \\
    &  \ \ \ \ \  + t_n[1] + (2(p-1)^n0,\ldots, 2(p-1)^n(p-2)) + \cdots \\
    &  \ \ \ \ \  + t_n[p-2] + ((p-1)(p-1)^n0,\ldots, (p-1)(p-1)^n(p-2)) + t_n[p-1]
\end{align*}
for $n \geq 0$.
For example, when $p = 3$, the first and second columns are
\begin{align*}
    t_1 &= (00,10,11,01,20,21,02),\\
    t_2 &= (000,100,110,010,200,210,020,\\
    & 120,121,\\
    &001,101,111,011,201,211,021,\\
    &220,221,\\
    &002,102,112,012,202,212,022).
 \end{align*}
 The same induction argument as Example \ref{example:odometer_from_stacking} again shows that $\coltop(t_n) = \langle0(p-1)^n \rangle$ for every integer $n \geq 0$. If $p \geq 3$, then both $0$ and $1$ are less than $p-1$. Consider the sequences $x_n=\overline{0(p-1)^n00^\infty}$ and $y_n =\overline{0(p-1)^n10^\infty}$, which both converge to $\alpha = \overline{0(p-1)^\infty}$. Any admissible map $T$ for $(t_n)$ must satisfy $T(\overline{0(p-1)^n00^\infty}) = \overline{1(p-1)^n0 0^\infty}$, which converges to $\overline{1(p-1)^\infty}$, and $T(\overline{0(p-1)^n10^\infty})= \overline{2(p-1)^n10^\infty}$, which converges to $\overline{2(p-1)^\infty}$. Hence, it is not possible for $T$ to be continuous on the erratic set.
\end{example}

It is even possible to have an eventually flat convergent column sequence with an erratic set that has positive Haar measure.

\begin{example}[Erratic Set with Positive Haar Measure]\label{ex:posmeasure}
    For $p \geq 3$, define a sequence $\{x_{n}\}$  by $x_{n} = n$ for $n=1,\ldots, p-1$ and, for $k\geq 1$, $x_{i+k(p-1)}$ is the $i$th element of $\mathbb{N}$ that is not in $\langle0\rangle \cup\bigcup_{j=0}^{k-1}\bigcup_{i=1}^{p-1}B_{1/p^{j+2}}(x_{i+j(p-1)})$. It is possible to show by induction that $x_{i+k(p-1)} \in \langle i \rangle$ for all $k \geq 0$. It follows from the construction and the strong triangle inequality that $\bigcup_{j=0}^{\infty}\bigcup_{i=1}^{p-1}B_{1/p^{j+2}}(x_{i+j(p-1)})$ is a disjoint union of sets. Define the following convergent column sequence in $\zp$:
    \begin{align*}
        t_0 &= \langle 0\rangle,\\
        t_{n+1} &\coloneqq t_n[0] +  B_{1/p^{n+2}}(x_{1+n(p-1)})\\
          &  \ \ \ \ \  + t_n[1] +  B_{1/p^{n+2}}(x_{2+n(p-1)}) + \cdots \\
           &  \ \ \ \ \  + t_n[p-2] +  B_{1/p^{n+2}}(x_{p-1+n(p-1)}) + t_n[p-1]
\end{align*}
for $n \geq 0$.
For example, when $p = 3$, the first and second columns are
\begin{align*}
    t_1 &= (00,10,01,20,02),\\
    t_2 &= (000,100,010,200,020,\\
    & 110,\\
    &001,101,011,201,021,\\
    &210,\\
    & 002,102,012,202,022).
 \end{align*}
    By the density of $\mathbb{N}$ in $\zp$, we have 
    \begin{align*}
        A &= \supp(t) \,\bs\, \bigcup_n{\supp(t_n)}\\
            &= \zp \backslash\left(\langle0\rangle \cup\bigcup_{j=0}^{\infty}\bigcup_{i=1}^{p-1}B_{1/p^{j+1}}(x_{i+j(p-1)})\right).\\
    \end{align*}
    The Haar measure of the set $A$ is $(p-2)/p$, which is positive when $p \geq 3$. Since the erratic set contains $A$, the erratic set has positive Haar measure. Again, consider the sequences $x_n=\overline{0(p-1)^n00^\infty}$ and $y_n =\overline{0(p-1)^n10^\infty}$, which both converge to $\alpha = \overline{0(p-1)^\infty}$. Any admissible map $T$ for $(t_n)$ must satisfy $T(x_n) \in \langle1\rangle$ and $T(y_n)\in  \langle2\rangle$. Hence, it is not possible for $T$ to be continuous on the erratic set.
\end{example}

\subsection{Topology of continuous maps} \label{subsec:topology_of_cont_maps}
Metric properties of maps on $\Z_p$ can sometimes be characterized in terms of their action on $p$-adic balls. We prove Lemma \ref{lem:lipschitz_iff_bdd_balls} as a curious example, showing that for measure-preserving transformations, Lipschitz continuity is equivalent to splitting balls into a bounded number of smaller balls. Recall the definitions of the forward and backwards erratic set of a convergent column sequence in Definition \ref{defn:erratic_set}. We use these notions to study the restrictions that continuity imposes on $p$-adic rank-one by balls map $T$. The erratic set of a column sequence $(t_n)$ is the set of points that don't lie in the domain of any column map $t_n$ and instead exist as limit points. Proposition \ref{prop:T_on_erratic set} shows that $T$ restricts to a map from the forward erratic set to the backwards erratic set. Considering this restriction later allows us to prove strong conditions imposed by continuity on a $p$-adic rank one by balls map $T$.

\begin{lem} \label{lem:lipschitz_iff_bdd_balls}
If $T: \Z_p \to \Z_p$ is a measure preserving transformation, it is Lipschitz if and only if there is an integer $k \ge 0$ such that the preimage $T^{-1} \mathcal{B}_r(x)$ of a $p$-adic ball is a union of $p^k$ balls of radii $p^{-k} r$.
\end{lem}
\begin{proof}
Suppose $T$ is Lipschitz with constant $C$. Let $k \ge 0$ be such that $p^k \ge C$. If $y$ lies in the preimage $T^{-1} \mathcal{B}_r(x)$ and $w \in \Z_p$ satisfies $|y - w|_p \le p^{-k} r$, then
\begin{equation*}
    |T z - x|_p \le \max\{|T z - T y|_p, |T y - x|_p\} \le r,
\end{equation*}
so $z \in T^{-1} \mathcal{B}_r(x)$. This shows that $T^{-1} \mathcal{B}_r(x)$ is a union of balls of radii $p^{-k} r$. Since $T$ is measure-preserving, the number of such balls is $p^k$.

To prove the converse, let $x, y \in \Z_p$. If $T x = T y$, we are done. Otherwise, let $r = p^{-1} |T x - T y|_p$, and let $B = \mathcal{B}_r(T x)$, so that $T x \in B$ but $T y \notin B$. By assumption, $T^{-1} B$ is a union of balls of radii $p^{-k} R$, so $x \in T^{-1} B$, $y \notin T^{-1} B$ implies $|x - y|_p > p^{-k} r$. Then $|x - y|_p \ge p^{-k+1} r = p^k |T x - T y|_p$, showing that $T$ is Lipschitz with constant $p^k$.
\end{proof}

\begin{lem} \label{lemma:cont_then_surj}
If $T$ is a continuous rank-one by balls map, then it is surjective.
\end{lem}
\begin{proof}
Suppose $T$ is continuous and is an admissible map for a convergent column sequence $(t_n)$. By Lemma \ref{lem:top_closures_equal}, whenever $y \in \supp(t)$, there exists a sequence of points $(y_i)_{i \ge 0}$ that converges to $y$, where $y_i \in \cup_n \codom(t_n)$. Since each $t_n$ is surjective, there exists a sequence $(x_i)_{i \ge 0}$ with $Tx_i = t_n(x_i)= y_i$, where $x_i \in \bigcup_n\dom(t_n)$. Let $(x_{i_k})_{k \ge 0}$ be a convergent subsequence of $(x_i)$, and let $x = \lim_{k \to \infty}{x_{i_k}}$. Since $T$ is continuous, $T x$ equals $\lim_{k \to \infty}{T \, x_{i_k}}$. But $(T x_i)$ converges to $y$, so the subsequence $T x_{i_k}$ also converges to $y$. Therefore, $T x = y$.
\end{proof}

\begin{prop} \label{prop:T_on_erratic set}
If $T$ is a continuous rank-one by balls map, then it restricts to a surjective map
\begin{equation*}
    T: \, H^+ \to H^-.
\end{equation*}
Moreover, $T^{-1} H^- = H^+$.
\end{prop}
\begin{proof}
Suppose $T$ is continuous and is an admissible map for a convergent column sequence $(t_n)$. By Lemma \ref{lemma:cont_then_surj}, it suffices to show that $T \, x \in H^-$ if and only if $x \in H^+$. Firstly, if $x \notin H^+$, then $x \in \dom(t_m)$ for some $m$, so $T \, x \in \codom(t_m)$ is not in $H^-$. For the other direction, suppose for the sake of contradiction that $x \in H^+$ but $T \, x \notin H^-$, so that $T \, x \in \take{t_m}{i} \subseteq \codom(t_m)$ for some $m$ and $i \ge 1$. Of course, $T^{-1} \, \take{t_m}{i} \supseteq \take{t_m}{i-1}$. But also, by Lemma \ref{lem:top_closures_equal}, there exists a sequence $(x_n)$ in $\bigcup_n{\dom(t_n)}$ that converges to $x$; and since $x \notin \dom(t_n)$ for any $n$, we may assume without loss of generality that $x_n \in \dom(t_n)$. Since $T \, x_n$ converges to $T \, x$, we may find $N \ge m$ such that $d(T \, x_N, T \, x) \le w(t_m)$. Let $0 \le j < h(t_N) - 1$ be such that $x_N \in \take{t_N}{j}$. Then $T \, \take{t_N}{j} \subseteq \take{t_m}{i}$, so the preimage
\begin{equation*}
    T^{-1} \, \take{t_m}{i} \supseteq \take{t_m}{i-1} \sqcup \take{t_N}{j}
\end{equation*}
has measure $w(t_m) + w(t_N) > w(t_m)$, violating that $T$ is measure-preserving.
\end{proof}

\subsubsection{Top and bottom limit points}
When $t_n = (t_n^{(0)}, \dots, t_n^{(h(t_n) - 1)})$ is a column, the associated map is defined at $t_n^{(i)}$ with $i < h(t_n)-1$ and undefined at the top level $\coltop(t_n)$. Also, the levels $t_n^{(i)}$ for $i > 0$ are in the image of this map, but no points map to the bottom level $\colbot(t_n)$. We will see that there is a point $\beta$, which we call the bottom limit point and which is at the bottom of every column, and that there may or may not exist a point $\alpha$, which we call the top limit point and which is at the top of every column. The behavior of a continuous $p$-adic rank-one by balls map $T$ at these two points will tell us much about its asymptotic properties.

\begin{prop}[Top and bottom limit points $\alpha, \beta$ of $(t_n)$] \label{prop:alpha_beta}
Let $(t_n)$ be a convergent column sequence. The forward and backwards erratic sets differ from each other by at most two points,
\begin{equation*}
    H^+ \,\bs\, H^- \subseteq \{\alpha\}, \quad
    H^- \,\bs\, H^+ \subseteq \{\beta\},
\end{equation*}
where we call $\alpha$ and $\beta$ the \emph{top} and \emph{bottom limit points}, respectively. In case one or both of them exist, they are determined by
\begin{equation*}
    \alpha \in \bigcup_{m = 0}^{\infty}{\bigcap_{n=m}^{\infty}{\coltop(t_n)}},
    \quad
    \beta \in \bigcup_{m = 0}^{\infty}{\bigcap_{n=m}^{\infty}{\colbot(t_n)}}.
\end{equation*}
The bottom limit point $\beta$ always exists because $\colbot(t_{n+1}) \subseteq \colbot(t_n)$, but the top limit point $\alpha$ may or may not exist.
\end{prop}
\begin{proof}
Let $A = \supp(t) \,\bs\, \bigcup_n{\supp(t_n)}$, so that $H^+, H^- \supseteq A$. Now, if there exists a point $\alpha \in H^+ \, \bs \, A$, it has to satisfy $\alpha \in \supp(t_m)$ for some $m$ yet $\alpha \notin \dom(t_n)$ for all $n$, so that
\begin{equation*}
    \alpha \,\in\, \bigcap_{n = m}^{\infty}{\coltop(t_n)},
\end{equation*}
where we use that $\supp(t_{n+1}) \supseteq \supp(t_n)$ and that $\supp(t_n) \, \bs \, \dom(t_n) = \coltop(t_n)$. But $\coltop(t_n)$ is a $p$-adic ball of radius $w(t_n)$ with $\lim_{n \to \infty}{w(t_n)} = 0$, so a point $\alpha$ in the intersection of these balls, if it exists, is unique. Likewise, the set difference $H^- \,\bs\, A$ can contain at most one point $\beta$ satisfying $\beta \in \colbot(t_n)$ for all sufficiently large $n$. Since $\coltop(t_n)$ and $\colbot(t_n)$ are disjoint, the points $\alpha$ and $\beta$ are distinct.
\end{proof}

A routine argument establishes a technical lemma to be used later.
\begin{lem} \label{lem:supp_minus_dom_is_alpha}
If $(t_n)$ is a convergent column sequence that has a top limit point $\alpha$, then
\begin{align*}
    \lr{\bigcup_{n=0}^{\infty}{\supp(t_n)}} \bs \lr{\bigcup_{n=0}^{\infty}{\dom(t_n)}} &= \{\alpha\},\\
    \lr{\bigcup_{n=0}^{\infty}{\supp(t_n)}} \bs \lr{\bigcup_{n=0}^{\infty}{\codom(t_n)}} &= \{\beta\},\\.
\end{align*}
\end{lem}
\begin{proof}
Suppose $x$ lies in $\supp(t_m) \bs \lr{\bigcup_{n=0}^{\infty}{\dom(t_n)}}$. For any $n \ge m$, we have $x \in \supp(t_m) \subseteq \supp(t_n)$. By assumption, $x \notin \dom(t_n)$ -- so the only option is that $x \in \supp(t_n) \bs \dom(t_n)$ lies in the top level of $t_n$. Thus, $x$ lies in the intersection of $\coltop(t_n)$ for all $n \ge m$, which is $\{\alpha\}$. The proof for the second statement is analogous.
\end{proof}

Lemma \ref{lem:alpha_mapped_to_beta} is a key result that will almost directly lead to Theorem \ref{thm:cont_finite_H_then_eventually_flat}. The action of $T$ on the forward erratic set $H^+$ is strongly restricted by Proposition \ref{prop:T_on_erratic set}. In the case when $H^+$ is finite, the restriction is strong enough to make $T$ eventually flat. We postpone the proof of eventual flatness until the discussion of incidence sets in Subsection \ref{subsec:incidence_sets}, and give here the topological portion of the proof.

\begin{lem}[Continuous with finite $H^+$ implies $T^{k+1} \, \alpha = \beta$] \label{lem:alpha_mapped_to_beta}
Suppose $T$ is an admissible map for a convergent column sequence $(t_n)$. If $T$ is continuous and $H^+$ is finite, then both the top and bottom limit points $\alpha, \beta$ of $(t_n)$ exist, and there is an integer $k \ge 0$ such that the top limit point is mapped to the bottom limit point under $k + 1$ iterations of $T$,
\begin{equation*}
    T^{k+1} \, \alpha = \beta.
\end{equation*}
\end{lem}
\begin{proof}
Recall from Proposition \ref{prop:alpha_beta} that the bottom limit point $\beta$ always exists. By Proposition \ref{prop:T_on_erratic set}, $T$ restricts to a surjective map from $H^+$ to $H^-$, and moreover, $T^{-1} H^- = H^+$. The set difference $H^- \,\bs\, H^+$ is the singleton set $\{\beta\}$. To have a surjection from $H^+$ to $H^-$, it has to be that $H^+ \,\bs\, H^-$ contains a point, and by Proposition \ref{prop:alpha_beta}, this point is the top limit point $\alpha$. Thus, $\alpha$ exists, in the sense that $\bigcap_{n \ge m}{\coltop(t_n)}$ is nonempty for sufficiently large $m$, so that $\coltop(t_{n+1}) \subseteq \coltop(t_n)$.

Since $T$ is a surjection between two finite sets of the same cardinality, it is a bijection. Let $x_0 = T(\alpha)$. For $i \ge 0$, if $x_i \ne \beta$, we may define $x_{i + 1}$ as $x_{i+1} = T (x_i)$. Suppose this procedure never terminates, so that we generate an infinite sequence $(x_i)_{i \ge 0}$. Let $A = \{x_1, x_2, \dots\}$ be the set of all $x_i$ except the zeroth point $x_0 = \alpha$. Then $T (A \sqcup \{\alpha\}) \subseteq A$, which is impossible because $T$ restricted to $H^+$ is a bijection and $A \subseteq H^+$ is finite.
\end{proof}

\subsection{Incidence sets} \label{subsec:incidence_sets}
If a $p$-adic rank-one by balls map is not isomorphic to an odometer, then it is admissible for a convergent column sequence that must have spacers. To describe the placement of spacers during the cutting and stacking procedure, we follow Foreman et.\ al.\ \cite{foreman2023} in defining the incidence set $I(t, s)$ of two columns. When $s \ge t$, we can view $s$ as being \dq{made from $t$ by cutting it into $w(t) / w(s)$ pieces and then stacking,} and the incidence set $I(t, s)$ quantifies how this stacking takes place.

\begin{definition} \label{defn:incidence_set}
The \emph{incidence set} $I(t, s)$ of two columns $s \ge t$ is defined as the set of indexes $i \in \{0, \dots, h(s) - 1\}$ such that the bottom level of $t$ is the union of the levels $\take{s}{i}$,
\begin{equation*}
    \take{t}{0} = \bigsqcup_{i \in I(t, s)}{\take{s}{i}}.
\end{equation*}
To see that this set exists, note that $\take{t}{0} \subseteq \supp(t) \subseteq \supp(s)$ is a $p$-adic ball of radius $w(t)$ contained within $\supp(s)$. The levels of $s$ are $p$-adic balls of radius $w(s) \le w(t)$. Therefore, there exists a subset of these balls whose union is precisely $\take{t}{0}$.
\end{definition}

Definition \ref{defn:incidence_set} can be motivated as follows. When $i \in I(t, s)$ is in the set, the next greatest element (if it exists) will be greater than $i$ by precisely the height of $t$ plus the number of spacers inserted after the subcolumn of $t$ in which $\take{s}{i}$ lies. This way, the incidence set encodes the placement of spacers.

\begin{prop}[Basic facts about incidence sets] \label{prop:incidence_set_basic}
If $s \ge t$, the incidence set $I(t, s)$ has the following properties.
\begin{enumerate}
    \item The incidence set includes zero, $0 \in I(t, s)$.
    \item The $i$-th level of $t$ can be written as the disjoint union of levels of $s$ from the index set $I(t, s) + i$,
\begin{equation*}
    \take{t}{i} = \bigsqcup_{j \in I(t, s)}{s^{(i + j)}}.
\end{equation*}
    \item The incidence set $I(t, s)$ contains $w(t) / w(s)$ elements.
    \item (Additivity.) If $s, t, r$ are columns with $s \ge t \ge r$, then
    \begin{equation*}
        I(r, s) = I(r, t) + I(t, s),
    \end{equation*}
    where the sum of two sets $A, B \subseteq \Z$ is defined as $\{a + b: a \in A, b \in B\}$.
    \item (Gap.) If $i < j$ are elements of $I(t, s)$, then 
    \begin{equation*}
        \quad j - i \ge h(t).
    \end{equation*}
\end{enumerate}
\end{prop}
\begin{proof}
(1) This follows from that $\take{s}{0} \subseteq \take{t}{0}$. (2) For $i=0$, this is the definition of $I(t,s)$. From the $i=0$ case, we derive the case of general $0 \le i < h(t)$ by acting $i$ times with the column map $t$,
\begin{equation*}
    \take{t}{i}
    = t^i(\take{t}{0})
    = s^i(\take{t}{0})
    = s^i\left(\bigsqcup_{j \in I(t, s)}\take{s}{j}\right)
    = \bigsqcup_{j \in I(t, s)}\take{s}{i+j},
\end{equation*}
where we firstly use that acting $i$ times on $\take{t}{0}$ produces $\take{t}{i}$ and secondly that $s(x) = t(x)$ on the domain of $t$. (3) The $p$-adic ball $\take{t}{0}$ of measure $w(t)$ is partitioned into $|I(t, s)|$ balls of measure $w(s)$. (4) The proof is an application of part 2 of this proposition,
\begin{equation*}
    \take{r}{0} = \bigsqcup_{i \in I(r, t)}{t^{(i)}} = \bigsqcup_{i \in I(r, t)}{\bigsqcup_{j \in I(t, s)}{s^{(i + j)}}} = \bigsqcup_{k \in I(r, t) + I(t, s)}{\take{s}{k}}.
\end{equation*}

To prove (5), suppose $j \ne i$ is nonzero. We know that $j - i$ is at least $h(t)$, since otherwise we would have the contradiction that different levels of $t$ are not disjoint,
\begin{equation*}
    \take{t}{0} \cap \take{t}{j - i} = \take{t}{0} \cap t^{j-i} \take{t}{0} \supseteq \take{s}{j} \cap t^{j-i} \take{s}{i} = \take{s}{j} \cap \take{s}{j} \neq \emptyset,
\end{equation*}
where we use that $\take{s}{i}, \take{s}{j} \subseteq \take{t}{0}$.
\end{proof}

\begin{remark}[We may assume non-stop branching] \label{rmk:non_stop_branching}
If $(t_n)$ is a convergent column sequence, without loss of generality, we may assume that
\begin{equation*}
    I(t_n, t_{n+1}) \supsetneq \{0\}
\end{equation*}
for all $n$. Indeed, since $\lim_{n \to \infty}{w(t_n)} = 0$, it has to be that $|I(t_n, t_{n+1})| \ge 1$ for infinitely many $n$. Let $(n_k)$ be the sequence of all such $n$. Then, $(t_{n_k})$ is a convergent column sequence with the same limiting properties as $(t_n)$. And if the branching ratio $w(t_n) \,/\, w(t_{n+1})$ is bounded by some $M > 1$, the ratio is likewise bounded for $(t_{n_k})$.
\end{remark}

As a first application of incidence sets, we are able to prove Proposition \ref{prop:bdd_cuts_not_mixing}, which shows that $p$-adic rank-one maps are not strongly mixing, unless the cutting and stacking construction allows cutting the columns into a number of slices that grows indefinitely. This proof is similar to the discussion of the Chacon map given, for example, in Lemma 6.5.1 of \cite{Si08}.

\begin{prop}[Bounded cuts precludes strong mixing] \label{prop:bdd_cuts_not_mixing}
Suppose $(t_n)$ is a convergent column sequence with bounded cuts, i.e., there exists some $\beta \ge 0$ such that $w(t_n) / w(t_{n+1}) \le p^\beta$ for all $n$. If $T$ is an admissible map for this convergent column sequence, then $T$ is not mixing.
\end{prop}
\begin{proof}
Let $N \ge 0$ be such that $w(t_N) < p^{-\beta}$, and consider the set $B = \colbot(t_N)$ of measure $\mu(B) = w(t_N)$. We will show that
\begin{equation*}
    \mu(T^{-u_n}(B) \cap B) \ge p^{-\beta} \mu(B)
\end{equation*}
for some increasing sequence $(u_n)_{n \ge N}$. If $n \ge N$, by Proposition \ref{prop:incidence_set_basic}, we can partition $B$ as $B = \bigsqcup_{i \in I_n}\take{t_n}{i}$, where we denote $I_n \coloneqq I(t_N, t_n)$. Let $u_n \ge h(t_n)$ be the smallest nonzero element of $I(t_n,t_{n+1})$ (Remark \ref{rmk:non_stop_branching}), so that $T^{u_n} \, \take{t_{n+1}}{0} \subseteq \take{t_n}{0}$. It follows that $T^{-u_n} \, \take{t_n}{i} \supseteq \take{t_{n+1}}{i}$ for all $0 \le i < h(t_n)$, and
\begin{equation*}
    T^{-u_n} B = \bigsqcup_{i \in I_n}{T^{-u_n} \take{t_{n}}{i}} \supseteq \bigsqcup_{i \in I_n}{\take{t_{n+1}}{i}}.
\end{equation*}
Since $\take{t_{n+1}}{0} \subseteq \take{t_n}{0}$, it follows that $\take{t_{n+1}}{i} \subseteq \take{t_n}{i} \subseteq B$ for $i \in I_n$. Therefore, $(T^{-u_n} B) \cap B$ contains $\take{t_{n+1}}{i}$ for all $i \in I_n$. Each of these is a ball of measure $w(t_{n+1}) \ge p^{-\beta} \, w(t_n)$, and we also know that $\mu(B) = |I_n| \, w(t_n)$. Therefore, the measure of $(T^{-u_n} B) \cap B$ is at least $p^{-\beta} \, \mu(B)$.
\end{proof}

\subsection{Incidence sets of eventually flat maps}
In the language of incidence sets, the simplicity of cutting and stacking for eventually flat maps translates into a simple formula for the incidence sets $I(t_m, t_n)$ (Propositions \ref{prop:eventually_flat_incidence_set_large_nm} and \ref{prop:eventually_flat_incidence_set}). Feeding this result into the framework of Foreman et.\ al.\ \cite{foreman2023} allows us to prove Theorem \ref{thm:eventually_flat_implies_odometer}, which states that eventually flat maps are isomorphic to an odometer.

Combining Lemma \ref{lem:alpha_mapped_to_beta} with basic results about incidence sets, we arrive at Theorem \ref{thm:cont_finite_H_then_eventually_flat}, which states that a continuous map with a finite erratic set is eventually flat.

\contFiniteHThenEventuallyFlat

\begin{proof}
Suppose $T$ is continuous and is admissible for a convergent column sequence $(t_n)$ with a finite erratic set. Recall from Lemma \ref{lem:alpha_mapped_to_beta} that both the top and bottom limit points $\alpha, \beta$ of $(t_n)$ exist, and that there is an integer $k \ge 0$ such that $T^{k+1} \alpha = \beta$. Let $m$ be large enough that $\coltop(t_{n+1}) \subseteq \coltop(t_n)$ whenever $n \ge m$ (which exists because the top limit point $\alpha$ exists), and require also that $h(t_m) > k$. Since $T^{k+1}$ is continuous, there exists a positive real number $\delta$ that gives the containment of $p$-adic balls $T^{k+1} \mathcal{B}(\alpha, \delta) \subseteq \mathcal{B}(\beta, w(t_m)) = \colbot(t_m)$. Let $N \ge m$ be large enough that $w(t_N) \le \delta$. Then,
\begin{equation} \label{tempeq:eventually_k_spacers_1}
    T^{k+1} \coltop(t_n) \subseteq \colbot(t_m) \quad \forall n \ge N.
\end{equation}
It remains to show that $T^{k+1} \coltop(t_n)$ is contained in $\colbot(t_n)$. The intuition for why none of $T^{k+1} \coltop(t_n)$ can end up in $\colbot(t_m) \bs \colbot(t_n)$ is that the difference $\colbot(t_m) \bs \colbot(t_n)$ consists of points \dq{deep} in the range of $t_n$, and these points cannot be reached by applying $T^{k+1}$ to $\coltop(t_n)$ because $k + 1$ is a \dq{small} number of iterations of $T$. We now proceed with the proof. By Proposition \ref{prop:incidence_set_basic}, $\colbot(t_m)$ can be partitioned into levels of $t_n$ as
\begin{equation} \label{tempeq:eventually_k_spacers_2}
    \colbot(t_m) = \colbot(t_n) \,\cup\, \bigcup_{i \in R}{t_n^{(i)}},
\end{equation}
where $R = I(t_m, t_n) \bs \{0\} \subseteq \{h(t_m), \dots, h(t_n) - 1\}$. Since $h(t_m) \ge k + 1$, we have that $T^{-k-1} \, \take{t_n}{i} = \take{t_n}{i-k-1}$ is disjoint from $\coltop(t_n)$, and therefore, $T^{k+1} \, \coltop(t_n)$ is disjoint from $\take{t_n}{i}$ for all $i \in R$. Together with equations \ref{tempeq:eventually_k_spacers_1} and \ref{tempeq:eventually_k_spacers_2}, this implies the desired result,
\begin{equation} \label{tempeq:eventually_k_spacers_3}
    T^{k+1} \coltop(t_n) \subseteq \colbot(t_n) \quad \forall n \ge N.
\end{equation}
\end{proof}

If $T$ is eventually flat with eventual spacer number $k$ when viewed as an admissible map of a convergent column sequence $(t_n)$, we think of $(t_n)$ as resulting from cutting and stacking where, for sufficiently large $n$, the stacking always uses $k$ spacers after all subcolumns but the last one, and uses zero spacers after the last subcolumn. Below we introduce some notation and then make this idea precise.

\begin{definition}
    Let $(t_n)$ be an eventually flat convergent column sequence with eventual spacer number $k$. We call $l_n \coloneqq h(t_n) + k$ and $r_n \coloneqq w(t_n) / w(t_{n+1})$ the $n$-th \emph{extended height} and \emph{branching number}, respectively.
    We also use the short-hand notation $I_{m, n} \coloneqq I(t_m, t_n)$.
\end{definition}

\begin{prop}[Cutting and stacking for eventually flat maps] \label{prop:eventually_flat_incidence_set_large_nm}
Suppose $(t_n)$ is an eventually flat convergent column sequence with settling number $\mathcal{N}$ and eventual spacer number $k$. For $n \ge \mathcal{N}$, the incidence sets of consecutive columns take the form
\begin{equation*}
    I(t_n, t_{n+1}) = \{0, l_n, \,\dots, (r_n - 1) \, l_n\}.
\end{equation*}
 Moreover, the height of the $n$-th column is determined by the recurrence
\begin{equation*}
    l_{n+1} = l_n \, r_n.    
\end{equation*}
By induction, the incidence sets for $n > m \ge \mathcal{N}$, are given by
\begin{equation*}
    I(t_m, t_n) = \{0, l_m, \dots, (R_{m, n} - 1) l_m\},
\end{equation*}
where $R_{m, n} = w(t_m) / w(t_n) = r_m \dots r_{n-1}$.
\end{prop}

\begin{proof}
Since $\colbot(s) \subseteq \colbot(t)$, we have that $i_0 = 0 \in I(t, s)$. By Proposition \ref{prop:incidence_set_basic}(5), each subsequent element of $I_{n,n+1}$ is separated from the previous one by $i_{a+1} - i_a = h(t_n) + d_a$ for some $d_a \ge 0$. By the definition of $k$ (Definition \ref{defn:eventually_flat}), it follows that $d_a = k$. Thus, the elements of $I_{n,n+1}$ are separated from each other by $l_n = h(t_n) + k$.

Since $\colbot(t_n)$ is a $p$-adic ball of radius $w(t_n)$ that is equal to a disjoint union of $|I_{n,n+1}|$ of $p$-adic balls of radius $w(t_{n+1})$, by conservation of measure, the number $|I_{n,n+1}|$ of these smaller balls has to be $r_n = w(t_{n+1}) / w(t_n)$. The definition of an eventually flat map states that, for $n \ge \mathcal{N}$, there are $k$ spacers after all subcolumns but the last one, and no spacer after the last subcolumn. Thus, $h(t_{n+1}) = r_n \, h(t_n) + (r_n - 1) \, k$, and
\begin{equation*}
    l_{n+1} = h(t_{n+1}) + k = r_n (h(t_n) + k),
\end{equation*}
as desired. To compute $I_{m, n}$ for any $\mathcal{N} \le m < n$, we apply the additivity of incidence sets,
\begin{align*} \begin{split}
    I_{m, n+1} = I_{m, n} + I_{n, n+1} = \{0, l_m, \dots, (R_{m, n} - 1) l_m\} + \{0, l_n, \dots, (r_n - 1) l_n\}&\\
            = \{0, l_m, \dots, (R_{m, n} - 1) l_m\} + \{0, R_{m, n} l_m, \dots, (r_n - 1) R_{m, n} l_m\}&.
\end{split} \end{align*}
\end{proof}

\begin{prop}[Incidence sets of eventually flat maps] \label{prop:eventually_flat_incidence_set}
Suppose $(t_n)$ is an eventually flat convergent column sequence with settling number $\mathcal{N}$ and eventual spacer number $k$. For large $n$ and small $m$, specifically for $n \ge \mathcal{N} \ge m$, the incidence set\begin{equation*}
    I_{m, n} = (I_{m, \mathcal{N}} + l_\mathcal{N} \Z) \cap \{0, \dots, h(t_n) - 1\}
\end{equation*}
consists of all integers in $0, \dots, h(t_n) - 1$ that are congruent, modulo $l_\mathcal{N}$, to an element of $I_{m, \mathcal{N}}$. 
\end{prop}
\begin{proof}
By Proposition \ref{prop:eventually_flat_incidence_set_large_nm}, an element of $I_{m, n} = I_{m, \mathcal{N}} + I_{\mathcal{N}, n}$ has the form $x = i + l_\mathcal{N} \, a$ for $i \in I_{m, n}$ and $0 \le a < R_{\mathcal{N}, n}$, so $x$ is congruent to $i$ modulo $l_\mathcal{N}$. Conversely, suppose $x = i + l_\mathcal{N} \, a$ for some $i \in I_{m, \mathcal{N}}$ and $a \in \Z$ is such that $0 \le x < h(t_n)$. Since $0 \le i < h(t_\mathcal{N}) \le l_\mathcal{N}$, it has to be that $0 \le a \, l_\mathcal{N} < h(t_n)$, and therefore, $0 \le a < R_{\mathcal{N}, n}$ and $x \in I_{m, \mathcal{N}} + I_{\mathcal{N}, n}$.
\end{proof}

Theorem 5.2 of Foreman et.\ al.\ \cite{foreman2023} provides a necessary and sufficient condition for $T$ being isomorphic to an odometer. Let $D + k \Z$ be the set of all integers congruent to any element of $D$ modulo $k$, and let $A \Delta B = (A \bs B) \cup (B \bs A)$ denote the symmetric difference of sets. We formulate Theorem 5.2 of Foreman et.\ al.\ in the language of $p$-adic rank-one maps.

\begin{thm}[Foreman et.\ al.\ \cite{foreman2023}, Theorem 5.2] \label{thm:foreman}
    Let $T$ be a $p$-adic rank-one map that is admissible for a convergent column sequence $(t_n)$. Then, $T$ is isomorphic to an odometer if and only if both of the following conditions hold:
\begin{itemize}
    \item[1.] There exists a positive integer $k$ such that for every real number $\eta > 0$, there exists an integer $N$ such that for all $n > m \ge N$, there exists an integer $j$ with
    \begin{equation*}
        \frac{|\{i \in I_{m, n}: i \not\equiv j \pmod{k}\}|}{|I_{m, n}|} < \eta.
    \end{equation*}
    \item[2.] For every nonnegative integer $m$ and real number $\eps > 0$, there exist integers $k$ and $N$ such that for all $n \ge N$, there exists a set $D \subseteq \Z$ with
    \begin{equation*}
        \frac{|\{i \le h(t_n): i \in D + k \Z\} \,\Delta\, I_{m, n}|}{|I_{m, n}|} < \eps.
    \end{equation*}
\end{itemize}
\end{thm}

These conditions can informally be understood as saying that eventually, the elements of $I_{m, n}$ become uniformly spaced. We proceed to show that Proposition \ref{prop:eventually_flat_incidence_set} proves sufficiently strong eventual uniformity of the incidence sets for Theorem \ref{thm:foreman} to apply.

\eventuallyFlatImpliesOdometer

\begin{proof}
To verify condition 1 of Theorem \ref{thm:foreman}, choose $k = l_{\mathcal{N}}$, and let $\eta > 0$ be a real number. Let $N = \mathcal{N}$ be the settling number of $T$, and let $j = 0$. By Proposition \ref{prop:eventually_flat_incidence_set_large_nm}, every element of $I_{m, n}$ is a multiple of $l_m$, which in turn is a multiple of $l_{\mathcal{N}}$. Therefore,
\begin{equation*}
    \{i \in I_{m, n}: i \not\equiv j \pmod{k}\} = \emptyset,
\end{equation*}
and the condition is satisfied. To verify condition 2, let $m$ be a nonnegative integer and $\eps > 0$ a real number. First, consider the case $m \ge \mathcal{N}$. Choose $k = l_m$, and let $N \ge m$ be large enough that $w(t_N) < \eps \, w(t_m)$. Let $n \ge N$, and choose $D = \{0\}$. Then, $n \ge N \ge m \ge \mathcal{N}$. By Proposition \ref{prop:eventually_flat_incidence_set_large_nm}, the incidence set
\begin{equation*}
    I_{m, n} = \{0, \dots, h(t_n) - 1\} \cap l_m \Z.
\end{equation*}
differs from the other set
\begin{equation*}
    \{i \le h(t_n): i \in D + k \, \Z\} = \{0, \dots, h(t_n)\} \cap l_m \Z
\end{equation*}
by at most one element, namely $h(t_n)$. Using that $w(t_N) < \eps \, w(t_m)$, we obtain the desired inequality
\begin{equation*}
    \frac{|\{i \le h(t_n): i \in D + k \Z\} \,\Delta\, I_{m, n}|}{|I_{m, n}|} \le \frac{1}{|I_{m, n}|} = \frac{w(t_n)}{w(t_m)} \le \frac{w(t_N)}{w(t_m)} < \eps.
\end{equation*}
Now, consider the case $m < \mathcal{N}$. Choose $k = l_\mathcal{N}$, and let $N \ge \mathcal{N}$ be large enough that $w(t_N) < \eps \, w(t_m)$. Let $n \ge N$, and choose $D = I_{m, \mathcal{N}}$. Then, $n \ge N \ge \mathcal{N} > m$, so by Proposition \ref{prop:eventually_flat_incidence_set}, the desired incidence set is
\begin{equation*}
    I_{m, n} = (I_{m, \mathcal{N}} + l_\mathcal{N} \Z) \cap \{0, \dots, h(t_n) - 1\},
\end{equation*}
which differs from
\begin{equation*}
    \{i \le h(t_n): i \in D + k \Z\} = (I_{m, \mathcal{N}} + l_\mathcal{N} \Z) \cap \{0, \dots, h(t_n)\}
\end{equation*}
by at most one element, $h(t_n)$. Therefore,
\begin{equation*}
    \frac{|\{i \le h(t_n): i \in D + k \Z\} \,\Delta\, I_{m, n}|}{|I_{m, n}|} \le \frac{1}{|I_{m, n}|} = \frac{w(t_n)}{w(t_m)} \le \frac{w(t_N)}{w(t_m)} < \eps.
\end{equation*}
Since conditions 1 and 2 are both satisfied, $T$ is isomorphic to an odometer.
\end{proof}

The significance of Theorem \ref{thm:eventually_flat_implies_odometer} is as follows. Eventual flatness is an easy property to verify -- in particular, Theorem \ref{thm:cont_finite_H_then_eventually_flat} proves that every continuous map with a finite erratic set is eventually flat. In contrast, isomorphism to an odometer is a quite restrictive condition because odometers are very simple dynamical systems.

\section{Bumpy column maps are weak mixing}
In Section \ref{sec:isom_to_odometer}, we presented sufficient conditions for when a map is isomorphic to an odometer and therefore not weakly mixing. In this section, we establish a partial converse by giving a sufficient condition for a map to be weak-mixing. Specifically, we introduce in Definition \ref{defn:bumpy_map} the notion of a bumpy column sequence. Whether a rank-one map is bumpy is quite easy to see from its cutting-and-stacking construction. We establish in Theorem \ref{thm:bumpy_implies_weak_mixing} that bumpiness implies double ergodicity and use the known result \cite{Si08} that double ergodicity implies weak mixing.

\begin{remark}[Infinite measure]
In this subsection, we establish double ergodicity under some conditions. The proof techniques should work for measure spaces of infinite measure (such as $\Q_p$).
\end{remark}

\begin{definition} \label{defn:bump}
A convergent column sequence $t=(t_n)$ has a \emph{bump} at the $n$-th stacking if one non-last\footnote{By \dq{non-last subcolumn} we mean a subcolumn which is not the last one during the stacking. Write $t_n^{(0)}$ as the disjoint union of $t_{n+1}^{(i)}$ for $i \in I(t_n, t_{n+1})$ (Definition \ref{defn:incidence_set}). Then each $t_{n+1}^{(i)}$ is the bottom of a subcolumn. The last subcolumn is the one with $t_{n+1}^{(i_{\textnormal{max}})}$ as its bottom, where $i_{\textnormal{max}} = \max I(t_n, t_{n+1})$.} subcolumn gets $k$ spacers while another such subcolumn gets $k+1$, for some number $k$. More precisely, there exist integers $k \ge 0$ and $0 \le a, b < h(t_{n+1})$ with
\begin{equation*}
    \ttb{t_{n+1}^{(a)}} \subseteq \ttb{t_n^{(0)}},\quad
    \ttb{t_{n+1}^{(b)}} \subseteq \ttb{t_n^{(1)}}.
\end{equation*}
such that
\begin{equation*}
    t^{-h(t_n)-k-1} \ttb{t_n^{(1)}} \supseteq \ttb{t_{n+1}^{(a)}} \cup \ttb{t_{n+1}^{(b)}}.
\end{equation*}
\end{definition}

\begin{figure}
    \centering
    \includegraphics[width=0.85\linewidth]{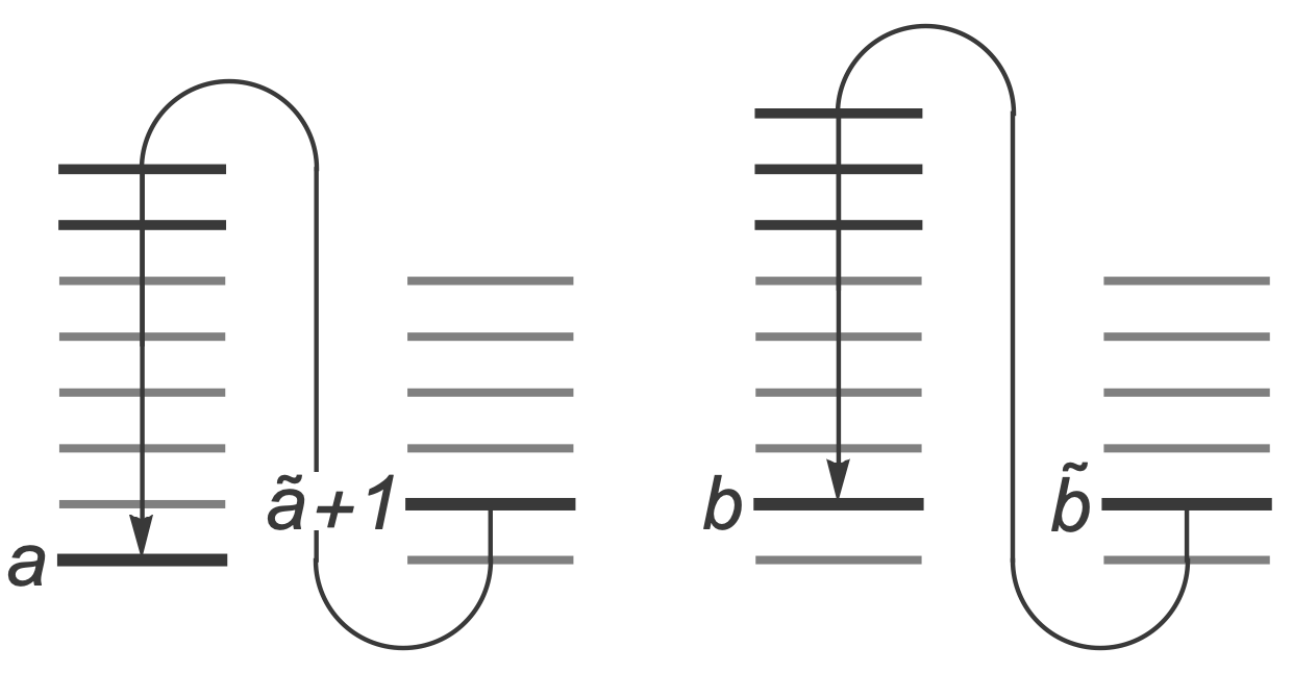}
    \caption{Suppose $t_{n+1}$ is formed from a column $t_n$ of height $h(t_n) = 6$ by cutting into four subcolumns and stacking with $2$ spacers after the first subcolumn and $2$ spacers after the third subcolumn. Since one non-last subcolumn gets $2$ spacers above it while another gets $2+1=3$, this is a bump (Definition \ref{defn:bump}) with $k = 2$. Indeed, consider levels $t_{n+1}^{(i)}$ with $i$ being $a = 0$, $\tilde{a}+1 = 9$, $b = 15$, $\tilde{b} = 24$, highlighted in the figure. While $t_{n+1}^{(\tilde{a}+1)}$ and $t_{n+1}^{(\tilde{b})}$ are both contained in $t_n^{(1)}$, due to the varied number of spacers, going down by $-h(t_n)-k-1 = 9$ levels brings $t_{n+1}^{(\tilde{a}+1)}$ to $t^{-h(t_n)-k-1}t_{n+1}^{(\tilde{a}+1)} = t_{n+1}^{(a)}$ which is contained in $t_n^{(0)}$ but $t_{n+1}^{(\tilde{b})}$ to $t^{-h(t_n)-k-1}t_{n+1}^{(\tilde{b})} = t_{n+1}^{(b)}$ which is contained in $t_n^{(1)}$.}
    \label{fig:bump_illust}
\end{figure}

\begin{remark} \label{remark:equivalent_bumps}
That the formal definition of a bump matches the informal motivation mentioned in Definition \ref{defn:bump} is illustrated in Figure \ref{fig:bump_illust}. Write $t_n^{(0)}$ as the disjoint union of $t_{n+1}^{(i)}$, where $i$ is in the incidence set $I(t_n, t_{n+1})$ (Proposition \ref{prop:incidence_set_basic}). The incidence set consists of $i$ such that $t_{n+1}^{(i)}$ is the bottom of some subcolumn. Suppose that a non-last subcolumn has $k$ spacers above it, and let $t_{n+1}^{(a)}$ be its bottom. If $t_{n+1}^{(\tilde{a})}$ is the bottom of the next subcolumn, then $t^{-h(t_n)-k-1}t_{n+1}^{(\tilde{a}+1)} = t_{n+1}^{(a)}$. Since $t_{n+1}^{(\tilde{a}+1)}$ is contained in $t_n^{(1)}$, it follows that
\begin{equation*}
    t_{n+1}^{(a)} \subseteq t^{-h(t_n)-k-1}t_n^{(1)}.
\end{equation*}
By similar reasoning, if another subcolumn has $k+1$ spacers above it and the bottom of this subcolumn is $t_{n+1}^{(b-1)}$ (note that it is $b-1$ instead of $b$), the desired containment is satisfied for $b$. This shows that if some subcolumn has $k$ spacers above it while another has $k+1$, Definition \ref{defn:bump} is satisfied.

Conversely, suppose integers $a, b$ match Definition \ref{defn:bump}. Firstly, note that since $t_{n+1}^{(a)}$ and $t_{n+1}^{(b)}$ are contained in $t^{-h(t_n)-k-1} \ttb{t_n^{(1)}}$, they are not in the last subcolumn. Also, $t_{n+1}^{(a)} \subseteq t_n^{(0)}$ and $t_{n+1}^{(b)} \subseteq t_n^{(1)}$ implies that $t_{n+1}^{(a)}, t_{n+1}^{(b-1)}$ are the bottom levels of some subcolumns. Since $t_{n+1}^{(a)} \subseteq t^{-h(t_n)-k-1}t_n^{(1)}$, the subcolumn with $t_{n+1}^{(a)}$ at the bottom has $k$ spacers over it, and the analogous condition for $b$ implies $k+1$ spacers.
\end{remark}

\begin{definition} \label{defn:bumpy_map}
For a positive integer $g$, a convergent column sequence $(t_n)$ is \emph{bumpy with maximum separation $g$} if it has a bump at most every $g$ stackings. In other words, for every $n \ge 0$, there exists some $m$ with $n \le m < n + g$ such that $(t_n)$ has a bump at the $m$-th stacking.
\end{definition}

Recall that a measure-preserving map $T$ on a probability space $(X, \lambda)$ is weakly mixing if $\lambda(T^{-n} A \cap B)$ converges Cezaro to $\lambda(A) \lambda(B)$ for all measurable $A, B$. The map is weakly doubly ergodic if for all $A, B \subseteq X$ of positive measure, there exists an integer $n$ such that
\begin{equation} \label{eq:double_ergodicity_defn}
    \lambda(T^{-n}(A) \cap A) > 0
    \quad\text{and}\quad
    \lambda(T^{-n}(A) \cap B) > 0.
\end{equation}
It is well-known that weak double ergodicity is equivalent to weak mixing (proved originally by Furstenberg \cite{Fu81}; see also Theorem 6.4.2 from \cite{Si08}). (This notion was first called double ergodicity and in infinite measure is different from weak mixing, see e.g. \cite{AdSi18}.  This is a useful result. Since we are working on a subset $X$ of $\Z_p$ and not all of $\Z_p$, the Haar measure must be modified to $\tilde\mu(A) = \mu(A) / \mu(X)$ to remain a probability measure. Advantageously, the notion of double ergodicity is unchanged when the measure is rescaled, so we may just verify equation (\ref{eq:double_ergodicity_defn}) in the case of the Haar measure.

We will find helpful the notion of fullness. 
\begin{definition}\label{defn:full}
    For $\eps > 0$ and $A, B$ measurable with $\mu(A)$ positive and finite, we say that \emph{$A$ is $(1-\eps)$-full of $B$} under the Haar measure if $\mu(A \bs B) < \eps \, \mu(A)$.
\end{definition}
To prove double ergodicity from bumpiness, suppose $A$ and $B$ in equation (\ref{eq:double_ergodicity_defn}) are levels of a column. Bumpiness of $T$ allows one to prove that under repeated preimages $T^{-1}$, the level $A$ \dq{smears out} and has not-too-small intersection with both $A$ and $B$, a result stated and proved in Lemma \ref{lemma:spreading_over_column} in the appendix. Double ergodicity then follows rather directly. The important technicality that, of course, not all measurable sets are balls, is patched up in Lemma \ref{lemma:pairwise_approx_by_col_levels}. In the proof of Theorem \ref{thm:bumpy_implies_weak_mixing}, we make the above argument precise.

\begin{thm} \label{thm:bumpy_implies_weak_mixing}
Let $(t_n)$ be a bumpy convergent column sequence with bounded cuts, and let $X \subseteq \Z_p$ be its support. If $T$ is an admissible $p$-adic rank-one by balls map for this sequence, $T$ is weakly doubly ergodic and therefore weakly mixing.
\end{thm}
\begin{proof}

Suppose $(t_n)$ is a convergent column sequence that is bumpy with maximum separation $g$ and has branching bounded by $p^\beta$. Suppose $T$ is an admissible map for $(t_n)$. By Lemma \ref{lemma:pairwise_approx_by_col_levels} with $\gamma = p^{-\beta g}$ and $\eps = p^{-\beta}/3$, there exist integers $n \ge 0$ and $0 \le j \le i < h(t_n)$ such that $U \coloneqq \ttb{t_n^{(i)}}$ is $(1 - \delta / 3)$-full of $A$ and $V \coloneqq \ttb{t_n^{(j)}}$ is $(1 - \delta/3)$-full of $B$, where $l \coloneqq i - j \ge 0$ and $\delta \coloneqq p^{-\beta (g \, l + 1)}$. Recall from Definition \ref{defn:full} that this means we have
\begin{align*} \begin{split}
    \mu(U \bs A) &\le (\delta / 3) \, \mu(U) \text{ and }\\
    \mu(V \bs B) &\le (\delta / 3) \, \mu(V).
\end{split} \end{align*}
By Lemma \ref{lemma:spreading_over_column}, there is some $H \ge 0$ such that $T^{-H}$ applied to one of these levels is a set that intersects both of the two levels in a region of not-too-small measure. More precisely, there exist integers $H \ge 0$, $m \le n + g \, l = n+g(i-j)$, and $0 \le a \le h(t_{m+1}) - h(t_n)$ and $0 \le b \le h(t_{m+1}) - h(t_n) + l$ such that
\begin{align*}
    & T^{-H}t_n^{(l)} \supseteq t_{m+1}^{(a)} \cup t_{m+1}^{(b)},\\
    & t_{m+1}^{(a)} \subseteq t_n^{(0)}, \quad t_{m+1}^{(b)} \subseteq t_n^{(l)}.
\end{align*}
Since $l < h(t_n)$ and $l + j = i < h(t_n)$, it follows that $a + j$ and $b + j$ are within the height of $t_{m+1}$, so that $T^j t_{m+1}^{(a)} = t_{m+1}^{(a+j)}$ and $T^j t_{m+1}^{(b)} = t_{m+1}^{(b+j)}$. Applying $T^j$ to the set containments above and using that $U$ and $V$ are the $i$-th and $j$-th levels of $t_n$, respectively, we find
\begin{align*}
    (T^{-H}U)\cap V &=\lr{T^{-H} \ttb{t_n^{(i)}}} \cap \ttb{t_n^{(j)}} \supseteq \ttb{t_{m+1}^{(a + j)}} \text{ and }\\
    (T^{-H}U)\cap U &=\lr{T^{-H} \ttb{t_n^{(i)}}} \cap \ttb{t_n^{(i)}} \supseteq \ttb{t_{m+1}^{(b + j)}}. 
\end{align*} 
Since the column sequence $t$ branches by at most $p^\beta$ each time, and since $m \le n + g \, l$, it follows that the width of $t_{m+1}$ is at least $p^{-\beta (g \, l + 1)}$ the width of $t_n$, which in turn is equal to the measure of $U$. Recall that we have previously defined $\delta$ to be precisely $p^{-\beta (g \, l + 1)}$. Thus,
\begin{align*} \begin{split}
    \mu(T^{-H}(U) \cap U) &\ge p^{-\beta (g \, l + 1)} \mu(U) = \delta \, \mu(U),\\
    \mu(T^{-H}(U) \cap V) &\ge p^{-\beta (g \, l + 1)} \mu(U) = \delta \, \mu(U).
\end{split} \end{align*}
Since $U$ is \dq{very full of $A$} and $V$ is \dq{very full of $B$,} and since $T^{-H}(U)$ and $V$ are guaranteed to intersect in a set whose measure is not too small, by a kind of triangle inequality it has to be that $T^{-H}(A)$ and $B$ intersect in a set of positive measure. Indeed,
\begin{align*} \begin{split}
    \mu(T^{-H}(A) \cap B) &\ge \mu(T^{-H}(U) \cap V) - \mu(U \bs A) - \mu(V \bs B)\\
    &\ge \delta \, \mu(U) - (\delta / 3) \, \mu(U) - (\delta / 3) \, \mu(U) > 0.
\end{split} \end{align*}
We have proven that $\mu(T^{-H}(A) \cap B) > 0$. A similar argument shows that $\mu(T^{-H}(A) \cap A) > 0$.
\end{proof}

\section{A continuous Chacon map} \label{sec:cont_chacon}
Can we engineer a $p$-adic rank-one map that is weakly mixing but not mixing and, at the same time, continuous? In Section \ref{sec:isom_to_odometer}, we showed that when $T$ is continuous and the erratic set is finite, the top limit point $\alpha$ has to eventually map to the bottom limit point $\beta$, which implies that the map $T$ is isomorphic to an odometer. We now consider the case of an infinite erratic set.

If $H$ is infinite, something can map to $\beta$ without coming from $\alpha$. We imagine that $\alpha, T \alpha, T^2 \alpha, \dots$ is an infinite sequence that does not reach $\beta$. Since the domain of $T$ is compact, the sequence has to have a limit point. The simplest scenario is when there is one limit point, call it $\omega$, so that $\lim_{n \to \infty}{T^n \alpha} = \omega$. Note that $T \omega = \lim_{n \to \infty}{T^{n+1} \alpha} = \omega$, so $\omega$ is a fixed point of $T$. Since $(T^n \alpha)$ is a sequence approaching $\omega$, by conservation of measure, we expect that some points have to be moving away from $\omega$. As a simple case, we informally imagine a sequence \dq{$T^{-n} \beta$} that converges to $\omega$ as $n \to \infty$ (writing $T^{-n} \beta$ would not be valid because $T$ is not necessarily invertible). To distinguish $T$ from an odometer, we wish to make it weakly mixing; therefore, we want to implement a Chacon-like trick of skipping a spacer. We proceed to implement this idea, producing a weakly mixing but not mixing $3$-adic rank-one map that is not only continuous but also $3$-Lipschitz.

\begin{figure}[h]
    \centering
    \includegraphics[width=0.7\textwidth]{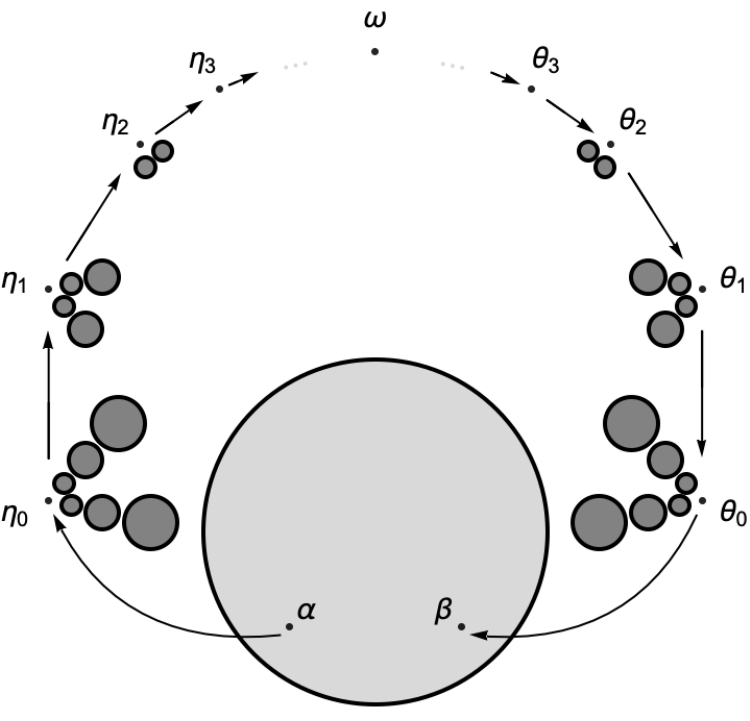}
    \caption{An illustration of the continuous Chacon map $T$. Spacers $C_{i j}^{s t}$ are located near the special points $\eta_i, \theta_i$. Each $\eta_i$ or $\theta_i$ has two sequences of balls of decreasing radii approaching it. The sequences $(\eta_i)$ and $(\theta_i)$ both converge to the infinity point $\omega$, with $\eta_i$ being mapped towards $\omega$ and $\theta_i$ away from it. The last $\theta$ point $\theta_0$ maps to the bottom limit point $\beta$, and the top limit point $\alpha$ is mapped to the first $\eta$ point $\eta_0$. The top and bottom limit points $\alpha, \beta$ both lie in the ball $\colbot(t_0) = \langle 1 1\rangle$. This illustrates the action of $T$ on erratic set $\{\eta_i, \theta_i, \omega\}$. The action of $T$ on column levels $\take{t_n}{i}$ is not illustrated but is partially determined by continuity.}
    \label{fig:cont_chacon_map}
\end{figure}

\begin{definition}[Continuous Chacon map]
The \emph{continuous Chacon map} $T$ is a $p$-adic rank-one map associated with the following sequence of columns. Recall the cutting and stacking notation of Section \ref{sec:p-adic_rank_one}. Let $t_0 = \langle 11 \rangle \subseteq \Z_3$ be the $3$-adic ball of numbers congruent to $4$ modulo $9$. The spacers $C^{ab}_{ij}$ are chosen to ensure continuity; they are $3$-adic balls defined by
\begin{equation*}
    C^{ab}_{ij} = \langle 2 2^i a 2^j b \rangle.
\end{equation*}
Then $(C^{01}_{n0}, \dots, C^{01}_{0n})$ denotes a tuple whose $i$-th entry is $C^{01}_{n-i, i}$ for $0 \le i \le n$. 
We define
\begin{align*} \begin{split}
    t_{1} =& t_0[0] +(C^{01}_{00})
        + t_0[1] + (C^{10}_{00}) + (C^{00}_{00}) + t_n[2],
\end{split} \end{align*}
and continue to define $t_n$ inductively as
\begin{align*} \begin{split}
    t_{n+1} =& t_n[0] + (C^{11}_{0n}, \dots, C^{11}_{n-1,1}) + (C^{01}_{n0}, \dots, C^{01}_{0n})\\
        + & t_n[1] + (C^{10}_{0n}, \dots, C^{10}_{n-1, 1}, C^{10}_{n0}) + (C^{00}_{n0}, \dots, C^{00}_{0n})\\
        +& t_n[2]
\end{split} \end{align*}
for $n \geq 1$.
In other words, $t_{n+1}$ is made by cutting $t_n$ into three subcolumns $t_n[0]$, $t_n[1]$, and $t_n[2]$ and stacking them, where we insert $2n + 1$ spacers after the first subcolumn, $2 n + 2$ after the second, and $0$ after the third. (We intentionally insert one more spacer after the second column, so that the sequence $t_n$ is bumpy with maximum separation $1$, as in Definition \ref{defn:bumpy_map}.) One can verify that the topological closure of the union of the supports $\supp(t_n)$ is
\begin{align} \begin{split} \label{eq:cont_chacon_domain_supp_plus_alpha_beta_omega}
    X = \{\omega\} \cup \{\eta_0, \eta_1, \eta_2, \dots\} \cup \{\theta_0, \theta_1, \theta_2, \dots\} \cup \bigcup_{n=0}^{\infty}{\supp(t_n)},
\end{split} \end{align}
where the completion points $\eta_i, \theta_i, \omega$ are
\begin{equation*}
    \omega \coloneqq \overline{2^\infty}, \quad \eta_i \coloneqq \overline{2 2^i 1 2^\infty}, \quad \theta_i \coloneqq \overline{2 2^i 0 2^\infty}.
\end{equation*}
We call $\eta_i$ the \emph{approaching points}, $\theta_i$ the \emph{receding points}, and $\omega$ the \emph{infinity point}. We define the \emph{continuous Chacon map} $T$ as the map which agrees with $t_n$ for all $n$ and acts on $\eta_i, \theta_i, \omega$ according to
\begin{equation} \label{eq:cont_chacon_special_points_specification}
    \alpha \mapsto \eta_0, \quad \eta_i \mapsto \eta_{i+1}, \quad \omega \mapsto \omega, \quad \theta_{i + 1} \mapsto \theta_i, \quad \theta_0 \mapsto \beta,
\end{equation}
where $\alpha = \overline{1 1 2^\infty}$ is the intersection of $\coltop(t_n) = \take{t_n}{h(t_n)-1}$ for all $n$ and $\beta = \overline{1 1 0^\infty}$ is the intersection of $\colbot(t_n) = \take{t_n}{0}$. This construction is illustrated in Figure \ref{fig:cont_chacon_map}.
\end{definition}

\begin{prop}\label{prop:cont_Chacon_weak_mixing}
The continuous Chacon map is weakly-mixing but not mixing.
\end{prop}
\begin{proof}
The map is a $p$-adic rank-one by balls map for the sequence $(t_n)$. In the cutting and stacking procedure, $2n+1$ spacers are inserted after $t_n[0]$ yet $2n+2$ are inserted after $t_n[1]$, so the column sequence is $1$-bumpy. By Theorem \ref{thm:bumpy_implies_weak_mixing}, $T$ is weakly mixing. At the same time, since each column $t_n$ is cut into three subcolumns $t_n[0], t_n[1], t_n[2]$, the cutting is bounded by $3$, so by Proposition \ref{prop:bdd_cuts_not_mixing}, $T$ is not mixing.
\end{proof}

What about the metric properties of the continuous Chacon map? How do we see that this map is, in fact, continuous? Note that $\lim_{i \to \infty}{\eta_i} = \lim_{i \to \infty}{\theta_i} = \omega$, and also that $\eta_i$ and $\theta_i$ are closure points of the unions of $C^{ab}_{i j}$:
\begin{align*} \begin{split}
    \{\eta_i\} &= \overline{\bigcup_{j \ge 0}{C_{i j}^{1 1}}} \bs \bigcup_{j \ge 0}{C_{i j}^{1 1}} = \overline{\bigcup_{j \ge 0}{C_{i j}^{1 0}}} \bs \bigcup_{j \ge 0}{C_{i j}^{1 0}},\\
    \{\theta_i\} &= \overline{\bigcup_{j \ge 0}{C_{i j}^{0 1}}} \bs \bigcup_{j \ge 0}{C_{i j}^{0 1}} = \overline{\bigcup_{j \ge 0}{C_{i j}^{0 0}}} \bs \bigcup_{j \ge 0}{C_{i j}^{0 0}}.
\end{split} \end{align*}
The spacers $C^{11}_{i j}$ and $C^{10}_{i j}$ are mapped by $T$ to become closer to $\omega$, while $C^{01}_{ij}$ and $C^{00}_{ij}$ are mapped away from $\omega$, in parallel to how $T \, \eta_i = \eta_{i+1}$ and $T \, \theta_i = \theta_{i-1}$.

\begin{prop} \label{prop:cont_chacon_lip_3}
The continuous Chacon map $T$ is Lipschitz with constant $3$. Moreover, $3$ is the optimal Lipschitz constant.
\end{prop}
\begin{proof}
The $3$-adic integers $\Z_3$ can be identified with infinite ternary strings $\sigma = (\sigma_0, \sigma_1, \dots)$ according to $x = \sum_{n=0}^{\infty}{\sigma_n \, 3^n} \in \Z_3$. In that case, $\sigma_n$ is called the $n$-th digit of $x$. For example, $-1 \in \Z_3$ is identified with the string $2^\infty = 222\dots$, namely, $\sigma_n = 2$ for all $n$. Let $i, j \ge 0$, and let $\sigma$ be an arbitrary infinite ternary string. One can verify that $T$ is described by the following cases, including the limiting cases. We write some limiting cases more than once, when they appear as a limit in more than one way.\\

The cases for $\langle11\rangle$ are
\begin{align*}
    110\sigma &\mapsto 201\sigma, &&\\
    112^i0\sigma &\mapsto 212^i1\sigma && \text{ for } i \geq 1,\\
    112^i1\sigma &\mapsto 212^i0\sigma && \text{ for } i \geq 0, \text{ and}\\
    \alpha = 112^\infty &\mapsto \eta_0 =212^\infty.&&
\end{align*}
The cases and limiting cases for $C_{i,j}^{11}$ are
\begin{align*}
    22^{i} 1 2^{j+1} 1 \sigma &\mapsto 22^{i+1} 1 2^j 1 \sigma && \text{for $i \ge 0$ and $j \ge 1$},\\
    \eta_i=22^i12^\infty &\mapsto \eta_{i+1}=22^{i+1}12^\infty && \text{for } i \geq 0,\\
    22^{i} 121 \sigma &\mapsto 22^{i+1}01\sigma && 
    \text{for } i \geq 0, \text{ and }\\
    \omega =2^\infty &\mapsto \omega. && 
\end{align*}
The cases and limiting cases for $C_{i,j}^{01}$:
\begin{align*}    
    22^{i+1} 0 2^j 1 \sigma &\mapsto 2 2^{i} 0 2^{j+1} 1 \sigma && \text{for } i \ge 0 \text{ and } j \geq 0,\\
    \theta_{i+1}=22^{i+1}0 2^\infty & \mapsto \theta_i =2 2^i 0 2^\infty && \text{for } i \ge 0,\\
    202^{i}1\sigma&\mapsto 110^i1\sigma && \text{for } i\geq 0, \text{ and}\\
    \theta_0=202^\infty&\mapsto \beta = 110^\infty. && 
\end{align*}
The cases and limiting cases for $C_{i,j}^{10}$:
\begin{align*}
    22^{i} 1 2^{j+1} 0 \sigma &\mapsto 22^{i+1} 1 2^j 0 \sigma && \text{for } i \geq 0 \text{ and } j \ge 0,\\
    \eta_i=22^i12^\infty &\mapsto \eta_{i+1}=22^{i+1}12^\infty && \text{for } i \geq 0,\\ 
    22^i10\sigma &\mapsto 22^i00\sigma  && \text{for } i \geq 0, \text{ and}\\
    \omega =2^\infty &\mapsto \omega. && 
\end{align*}
The cases and limiting cases for $C_{i,j}^{00}$:
\begin{align*}    
    2 2^{i+1} 0 2^j 0 \sigma &\mapsto 2 2^{i} 0 2^{j+1} 0 \sigma \quad \text{if $i \ge 0$}&& \text{for } i \ge 0 \text{ and } j \geq 0,\\
    \theta_{i+1}=22^{i+1}0 2^\infty & \mapsto \theta_i =2 2^i 0 2^\infty && \text{for } i \ge 0,\\
    202^i0\sigma &\mapsto 110^i2\sigma && \text{for } i \ge 0, \text{ and }\\
    \theta_0 = 202^\infty &\mapsto \beta=110^\infty.&&
\end{align*}
Observe that the first $k=i+j+2$ digits of $T \, x$ are determined by the first $k + 1=i+j+3$ digits of $x$, for all $k \ge 1$. This proves that $T$ is $3$-Lipschitz. Since $|T x - T y|_3 = 3 |x - y|_3$ for $x = 1 2 1 0^\infty$ and $y = 1 2 2 0^\infty$, $T$ cannot be Lipschitz with a constant $C < 3$.
\end{proof}

\begin{prop} \label{prop:cont_chacon_bijective}
The continuous Chacon map $T$ is bijective.
\end{prop}
\begin{proof}
Let $y \in \supp(T)$.

Case 1: $y \in \codom(t_n)$ is in the codomain of some column map. By the bijectivity of column maps, if we only look inside $\dom(t_n)$, there is exactly one $x \in \dom(t_n)$ such that $t_n(x) = y$; by Definition \ref{defn:admissible_map}, $T(x) = y$. To establish uniqueness, suppose $z \in \dom(T)$ satisfies $T(z) = y$. Case 1a: $z \in \dom(t_m)$ for some $m$. With $k = \max\{n, m\}$, Definitions \ref{defn:column_extension} and \ref{defn:admissible_map} state that $t_k(z) = t_m(z) = T(z) = y$; on the other hand, $t_k(x) = t_n(x) = y$. Bijectivity of column maps implies that $z = x$. Case 1b: $z \in \supp(t_m)$ for some $m$, yet $z \notin \dom(t_k)$ for any $k$. By Lemma \ref{lem:supp_minus_dom_is_alpha}, the only possibility is $z = \alpha$; but $T(\alpha) = \eta_0$ does not lie in any column, so this case is impossible. Case 1c: $z \notin \supp(t_m)$ for any $m$. By equation \ref{eq:cont_chacon_domain_supp_plus_alpha_beta_omega}, $z$ is equal to one of $\omega$, $\theta_k$, or $\eta_k$ for some $k \ge 0$; for either of these options, $T(z)$ does not lie in the codomain of any column, so this case is also impossible.

Case 2: $y \notin \codom(t_n)$ does not lie in the codomain of any column map. By Lemma \ref{lem:supp_minus_dom_is_alpha} and equation \ref{eq:cont_chacon_domain_supp_plus_alpha_beta_omega}, $y$ could be $\beta, \omega$, $\eta_k$, or $\theta_k$ for some $k \ge 0$. A solution $x$ to $T(x) = y$ has to lie outside of $\dom(t_n)$ for any $n$; therefore, $x$ has to be one of $\alpha$, $\omega$, or $\theta_{k'}$ or $\eta_{k'}$ for some $k' \ge 0$. By equation \ref{eq:cont_chacon_special_points_specification}, we verify that there is exactly one solution $x$.
\end{proof}

\section{Larger Erratic Sets}\label{sec:uncountable}

It is also possible for a convergent column sequence to have an uncountable erratic set.

\begin{example}[Uncountable Erratic Set]\label{ex:uncountable}
        Let $w^n_{k}$ be the $k$th word in dictionary order among the words of length $n$ from the alphabet $\{1,2\}$. Define the following convergent column sequence in $\zthree$:
    \begin{align*}
        t_0 &= \langle 0\rangle,\\
        t_1 &= t_0[0]+ t_0[1] + \langle10 \rangle + \langle20\rangle+ t_0[2], \text{ and}\\
        t_{n} &= t_{n-1}[0]+t_{n-1}[1]+\langle w^n_1 0\rangle + \cdots + \langle w^n_{2^n}0\rangle + t_{n-1}[2].
    \end{align*}
 Every point in $\zthree$ that has $0$ as a coefficient is in $\supp(t_n)$ for some $n$. Note that $\beta = 0^\infty$ is the bottom point and $\alpha = 02^\infty$ is the top point.  The set $A = \supp(t) \,\bs\, \bigcup_n{\supp(t_n)}$ contains every point in $\zthree$ that does not have $0$ as a coefficient, which is an uncountable set. There does not exist a continuous admissible rank-one by balls map for the sequence $(t_n)$. For example, $x_n = 12^n10^\infty$ and $y_n = 12^n20^\infty$ both converge to $12^\infty \in A$. Since $x_n, y_n \in \supp(t_{n+2})$, any admissible rank-one by balls map $T$ must satisfy $T(x_n) = 12^{n+1}0$ and $T(y_n) = 21^{n+1}0$, which converge to different limits in $A$. Hence, $T$ cannot be continuous on the erratic set.
\end{example}

\begin{example}[A Continuous Extension to an Uncountable Erratic Set]\label{ex:uncountable_continuous}
    Let $w_k^1 = k$ for $k = 1, \ldots, p-1$. For $n \geq 1$ and $k = 1, \cdots, (p-1)^{n+1}$, define 
    \begin{equation*}
    w_k^{n+1} = w_{k\mod{(p-1)^n}}^n \left\lceil \dfrac{k}{(p-1)^n}\right\rceil.
    \end{equation*}
    Define the following convergent column sequence in $\zp$:
    \begin{align*}
        t_0 &= \langle 00\rangle \text{ and}\\
        t_{n} &= t_{n-1}[0]+\langle w^n_1 00 \rangle +\cdots +\langle w^n_{(p-1)^n}00 \rangle \\
        & + t_{n-1}[1] +\langle w^n_1 01 \rangle +\cdots +\langle w^n_{(p-1)^n}01 \rangle \\
        &+ \cdots  \\
        & + t_{n-1}[p-2] +\langle w^n_1 0(p-2) \rangle +\cdots +\langle w^n_{(p-1)^n}0(p-2) \rangle \\
        &+ t_{n-1}[p-1],
    \end{align*}
For example, when $p=3$, the first and second columns are 
    \begin{align*}
        t_{1} &= (000,100,200,001,101,201,002) \text{ and } \\
        t_2 &= (0000,1000,2000,0010,1010,2010,0020,\\
            & 1100, 2100, 1200, 2200, \\
            & 0001,1001,2001,0011,1011,2011,0021,\\
            & 1101, 2101, 1201, 2201, \\
            &0002,1002,2002,0012,1012,2012,0022).
    \end{align*}

Note that $\beta = \overline{0^\infty}$ is the bottom point and $\alpha = \overline{00(p-1)^\infty}$ is the top point.  The set $A = \supp(t) \,\bs\, \bigcup_n{\supp(t_n)}$ contains every point in $\zthree$ that does not have $0$ as a coefficient, which is an uncountable set. There exists a continuous admissible map $T$ for the sequence $(t_n)$. By continuity, $T(\alpha) = \overline{1^\infty}$ and $T(\overline{2^\infty}) = \beta$. Let $f:A \rightarrow \mathbb{Z}_{p-1}$ be the homeomorphism that subtracts 1 from every coefficient, so 
\begin{equation*}
    f(\sum_{i=0}^\infty x_i p^i) = \sum_{i=0}^\infty(x_i-1)(p-1)^i.
\end{equation*}
On $A$, we have $T(x) = f^{-1}(f(x) +1)$.
\end{example}

    Note that $A$ in Examples \ref{ex:uncountable}-\ref{ex:uncountable_continuous} is contained in $\zthree \backslash \supp(t_n)$, which is a disjoint union of $2^{n+1}$ balls of radius $1/3^{n+1}$. From this, it is possible to show that the erratic set of Example \ref{ex:uncountable} has Haar measure $0$ and Hausdorff dimension $2/3$.\\

We end this section by remarking how we can use our construction to obtain infinite measure examples. If we allow spacers in $\qp$, it is possible to use cutting and stacking to define at a transformation whose support has infinite measure.

\begin{example}{A bumpy convergent column sequence on $\Q_3$}\label{ex:Q3}
    Define $t_0 = \Z_3$. Given $t_n$, cut the column into three subcolumns. Use the balls of radius $1/3^{n+1}$ in $\mathcal{B}(0, p^{n+1})\backslash \mathcal{B}(0, p^{n})$ for spacers. There are $2\cdot 3^{2n+1}$ such balls. In dictionary order on the coefficients, stack $2\cdot 3^{2n}$ of the balls above $t_n[0]$, $2\cdot 3^{2n}+1$ of the balls above $t_n[1]$, and $2\cdot 3^{2n}-1$ of the balls above $t_n[2]$. This example has $\supp(t)=\Q_3$. It has $H^+ = \emptyset$ and $H^-=\{0\}$. The column map is continuous but not uniformly continuous. Since the convergent column sequence is bumpy, the column map is weakly doubly ergodic by Theorem \ref{thm:bumpy_implies_weak_mixing}.
\end{example}

\begin{remark}
    Note that compactness is important in Theorem \ref{thm:cont_finite_H_then_eventually_flat}. Example \ref{ex:Q3} has a finite erratic set and the column map is continuous on $\Q_3$, but the convergent column sequence is not eventually flat. In particular, the proof of Lemma \ref{lemma:cont_then_surj} fails at the point of trying to find a convergent subsequence.
\end{remark}

\begin{appendices}

\section{Appendix: Some measure-theoretic lemmas}
Set containment $B \subseteq A$ is too strong of a condition in the measure-theoretic context, since it fails even if $B \bs A$ has measure zero. Recall the definition of \emph{$(1 - \eps)$-full} from Definition \ref{defn:full}, which is a weaker notion. We prove some technical lemmas about it.

By \cite[Lemma 2.8.6]{Si08}, the semiring of open balls is a sufficient semiring, so if $A \subseteq \Z_p$ has positive measure and if $\eps > 0$ is any real number, there exists a $p$-adic ball $B$ such that $B$ is $(1 - \eps)$-full of $A$. In Lemma \ref{lemma:approx_by_column_balls}, we prove that if $t=(t_n)$ is a convergent column sequence and $A \subseteq \supp(t)$, we may assume that $B = t_n^{(i)}$ is a level of $t$.

We adapt some known results to the setting of $p$-adic rank-one by balls maps. Firstly, we prove in Lemma \ref{lemma:double_approximation} a $p$-adic version of the double approximation lemma (Lemma 6.5.4 in \cite{Si08}), which states that, in a ball that is $3/4$-full of a positive measure set $A$, more than half of the sub-balls of small enough radius are $(1-\eps)$-full of $A$. Secondly, we prove in Lemma \ref{lemma:pairwise_approx_by_col_levels} that a pair of sets of positive measure can be approximated by nearby levels of a convergent column sequence $t$. Lemma \ref{lem:fullness_of_subsets} is a simple but important property of being $(1-\eps)$-full.

\begin{lem}[Fullness of subsets] \label{lem:fullness_of_subsets}
 Suppose $B = \bigsqcup_{n=1}^{\infty}{B_n}$ is a partition of $B$ into measurable subsets. If $B$ is $(1 - \eps)$-full of $A$, then at least one $B_n$ is $(1 - \eps)$-full of $A$.
\end{lem}
\begin{proof}
We give a proof by contrapositive. If all $B_n$ are not $(1 - \eps)$-full of $A$, we would have
\begin{equation*}
    \mu(B \bs A) = \sum_n{\mu(B_n \bs A)} > \eps \, \sum_n{\mu(B_n)} = \eps \, \mu(B),
\end{equation*}
Then $B$ is not $(1 - \eps)$-full of $A$.
\end{proof}

\begin{lem}[Approximation by column levels] \label{lemma:approx_by_column_balls}
Let $T$ be a rank-one by balls map, so it is admissible for a convergent column sequence $t=(t_n)$ such that $\mu(H^+)=\mu(H^-) = 0$. If $A \subseteq \supp(T)$ has positive Haar measure, then for any $\eps > 0$ there exists a level of $t$ that is $(1 - \eps)$-full of $A$.
\end{lem}
\begin{proof}
Consider the union of erratic sets $H = H^+ \cup H^-$ of $t$, so that $\supp(T) \bs H$ is a countable union of $p$-adic balls. Since $H$ has measure zero, we have $\mu(A \bs H) > 0$. Let $B$ be a $p$-adic ball that is $(1 - \eps)$-full of $A \bs H$. The intersection $U = (\supp(T) \bs H) \cap B$ is a countable union of $p$-adic balls. Since $A \bs H$ is contained in $\supp(T) \bs H$, it follows that
\begin{equation*}
    \mu((A \bs H) \cap (\supp(T) \bs H) \cap B) = \mu((A \bs H) \cap B) \ge (1 - \eps) \mu(B) \ge (1 - \eps) \mu(U),
\end{equation*}
so that $U$ is $(1 - \eps)$-full of $A \bs H$. At least one of the $p$-adic balls making up $U$ has to be $(1 - \eps)$-full of $A \bs H$, and therefore of $A$. This ball is either a level of $t$ or a union of levels of $t$; in the latter case, at least one of the levels has to be $(1 - \eps)$-full of $A$.
\end{proof}
\begin{remark}[Multiple approximation by column levels] \label{remark:approx_by_column_balls_multiple}
If $A_1, \dots, A_k \subseteq \supp(T)$ are sets of positive measure, by Lemma \ref{lemma:approx_by_column_balls}, we can find levels $C_i$ such that $C_i$ is $(1 - \eps)$-full of $A_i$. A priori, $C_i$ will be levels of different columns $t_{n_i}$. But by letting $n_\text{max} = \max\{n_1, \dots, n_k\}$, writing the levels of $t_{n_i}$ as unions of levels of $t_{n_\text{max}}$, and applying Lemma \ref{lem:fullness_of_subsets}, we may assume that $C_i$ are all levels of the same column $t_{n_\text{max}}$.
\end{remark}

\begin{lem}[Double approximation] \label{lemma:double_approximation}
Let $B = a + p^m \Z_p$ be a $p$-adic ball. For any $n \geq m$, we may write $B$ as the disjoint union of sub-balls $B_0 \sqcup \dots \sqcup B_{p^{n-m}-1}$, where
\begin{equation*}
    B_i \coloneqq a + p^m i + p^n \Z_p, \quad\quad i \in \{0, \dots, p^{n-m} - 1\}.
\end{equation*}
Suppose $A \subseteq \Z_p$ has positive measure and $B$ is $3/4$-full of $A$.
For any tolerance $\delta > 0$, there exists an integer $N \ge m$ such that whenever $n \ge N$, the number of integers $0 \le i < p^{n-m}$ such that the sub-ball $B_i$ is $(1-\delta)$-full of $A$ is strictly greater than $p^{n-m} / 2$.
\end{lem}
\begin{proof}
Let $A' \coloneqq A \cap B$ be the part of $A$ inside of $B$, and let $\alpha = (1/4) \left(1 + 1 / \delta\right)^{-1}$. Let $\mathcal{O}_1, \dots, \mathcal{O}_l \subseteq B$ be a finite collection of $p$-adic balls such that their union $C = \mathcal{O}_1 \sqcup \dots \sqcup \mathcal{O}_l$ approximates $A'$ to high precision,
\begin{equation*}
    \mu(C \Delta A') \le \alpha \, \mu(B),
\end{equation*}
where $C \Delta A' = (C \bs A') \cup (A' \bs C)$ is the symmetric difference of sets. (Such a collection exists because $A'$ is measurable.) Let $N'$ be an integer such that $p^{-N'}$ is the radius of the smallest ball $\mathcal{O}_i$, and let $N = \max\{N', m\}$.

To show that this value of $N$ satisfies the statement of the lemma, let $n \ge N$. Every ball $\mathcal{O}_i$ can be written as a disjoint union of $p$-adic balls of radius $p^{-n}$, and therefore, $C$ can be written as
\begin{equation*}
    C = \bigsqcup_{i \in Q}{B_i}
\end{equation*}
for some $Q \subseteq \{0, \dots, p^{n-m} - 1\}$, with $B_i = a + p^m \, i + p^n \Z_p$. Since $B$ is $3/4$-full of $A$, $C \subseteq B$, and $A' \subseteq B$, we have
\begin{equation*}
    \mu(B \backslash C) \le  \mu(B \backslash A') + \mu(A'\backslash C) \le (1/4+\alpha) \mu(B).
\end{equation*}

Let $Q'$ be the set of indexes $i$ for which $B_i$ is $(1-\delta)$-full of $A$, and let $C' \coloneqq \bigsqcup_{i \in Q'}{B_i}$ be a subset of $C$ built out of $(1 - \delta)$-full balls. Whenever $i$ is in $Q$ but not in $Q'$, the failure of $B_i$ to be $(1-\delta)$-full of $A$ tells us that $\mu(B_i \bs A) > \delta \, \mu(B_i)$. Of course, $B_i \bs A$ is equal to $B_i \bs A'$. Then, $\mu(C \backslash C') < \frac{\alpha}{\delta} \mu(B)$ because
\begin{align*} \begin{split}
    \mu(C \backslash C') &= \frac{1}{\delta} \sum_{i \in Q \bs Q'}{\delta \, \mu(B_i)} < \frac{1}{\delta} \sum_{i \in Q \bs Q'}{\mu(B_i \bs A')} \le \frac{1}{\delta} \sum_{i \in Q}{\mu(B_i \bs A')}\\
    &= \frac{1}{\delta} \mu(C \bs A') \le \frac{1}{\delta} \mu(C \Delta A') \le \frac{\alpha}{\delta} \mu(B).
\end{split} \end{align*}
The fraction $\mu(B \backslash C') / \mu(B)$ of integers $i \in \{0, \dots, p^{n-m}-1\}$ such that $B_i$ is not $(1-\delta)$-full of $A$ is strictly less than $1/2$. Indeed, $C' \subseteq C \subseteq B$ and 
\begin{equation*}
    \mu(B \backslash C') = \mu(B \backslash C) + \mu(C \backslash C') < (\alpha + 1/4 + \frac{\alpha}{\delta}) \mu(B) = \frac{1}{2} \mu(B).
\end{equation*}
Since $C' \subseteq B$ encompasses more than half of the measure of $B$, it has to be that $Q'$ contains more than half of the integers $\{0, \dots, p^{n-m} - 1\}$.
\end{proof}

\begin{lem}[Pairwise approximation by column levels] \label{lemma:pairwise_approx_by_col_levels}
Suppose $T$ is a $p$-adic rank-one by balls map and $A, B \subseteq \text{dom}(T)$ are sets of positive measure. Given positive real numbers $\eps$ and $\gamma$, there exist integers $n \ge 0$ and $0 \le j \le i < h(t_n)$ such that
\begin{align*} \begin{split}
    U &\coloneqq \text{$\ttb{t_n^{(i)}}$ is $(1 - \gamma^l \eps)$-full of $A$ and}\\
    V &\coloneqq \text{$\ttb{t_n^{(j)}}$ is $(1 - \gamma^l \eps)$-full of $B$},
\end{split} \end{align*}
where $l \coloneqq i - j \ge 0$. In other words, a pair of positive measure sets can be well approximated by levels of the column sequence $t$ that are not too far apart.
\end{lem}
\begin{proof}
By Remark \ref{remark:approx_by_column_balls_multiple}, there exist some integers $N \ge 0$ and $0 \le v \le u < h(t_N)$ such that $\ttb{t_N^{(u)}}$ is $3/4$-full of $A$ and $\ttb{t_N^{(v)}}$ is $3/4$-full of $B$. Let $l = u - v \ge 0$. Recall that every ball $\ttb{t_N^{(i)}}$ has radius $w(t_N)$, and that for an integer $n \ge N$, we may write $\ttb{t_N^{(i)}}$ as a disjoint union of smaller balls of radius $w(t_n)$. By Lemma \ref{lemma:double_approximation}, there exists an integer $n \ge N$ such that strictly more than half of the $w(t_n)$-sub-balls of $\ttb{t_N^{(u)}}$ are $(1 - \gamma^l \eps)$-full of $A$, and strictly more than half of the $w(t_n)$-sub-balls of $\ttb{t_N^{(v)}}$ are $(1 - \gamma^l \eps)$-full of $B$. Recall the definition of incidence sets from Definition \ref{defn:incidence_set} and the shorthand $I_{N,n} = I(t_N,t_n)$ from Remark \ref{remark:approx_by_column_balls_multiple}. By Proposition \ref{prop:incidence_set_basic},
$|I_{N,n}| = w(t_N)/w(t_n)$ and
\begin{equation*}
    \ttb{t_N^{(k)}} = \bigsqcup_{m \in I_{N,n}}{\ttb{t_n^{(k+m)}}}
\end{equation*}
for all $0 \le k < h(t_N)$. We know that more than $|I_{N,n}|/2$ of the balls $\ttb{t_n^{(u + m)}}$, for $m \in I_{N,n}$, are $(1 - \gamma^l \eps)$-full of $A$, and that more than $|I_{N,n}|/2$ of the balls $\ttb{t_n^{(v + m)}}$, for $m \in I_{N,n}$, are $(1 - \gamma^l \eps)$-full of $B$. By the pigeonhole principle, there exists some common $m \in I_{N,n}$ such that $\ttb{t_n^{(u + m)}}$ is $(1 - \gamma^l \eps)$-full of $A$ and $\ttb{t_n^{(v + m)}}$ is $(1 - \gamma^l \eps)$-full of $B$. Letting $i = u + m$ and $j = v + m$ completes the proof.
\end{proof}

Lemma \ref{lemma:spreading_over_column} proves that bumpy maps satisfy a property slightly more general than the one specified in the definition of a bump. Specifically, while having a bump means that a single level of a column can be \dq{spread over} two adjacent levels by applying $T^{-S}$ for some $S$, Lemma \ref{lemma:spreading_over_column} proves that it is possible to spread over levels separated by any $l \ge 1$. (Having a bump is then the special case with $l = 1$.) Furthermore, Lemma \ref{lemma:spreading_over_column} provides a bound that spreading over separation $l$ requires no more than $g \, l$ cutting and stacking iterations. Indeed, the reason to require bumpiness, as opposed to just require infinitely many bumps, is to be able to have the $g \, l$ bound. We will later use this bound in the context of measure theory.

\begin{lem}[Iterated bumping] \label{lemma:spreading_over_column}
Suppose $t=(t_n)$ is a convergent column sequence that is bumpy with maximum separation $g$. Let $n \ge 0$ be an integer, and let $0 \le l < h(t_n)$. There exist integers $H \ge 0$, $m \le n + g \, l$, and $0 \le a, b < h(t_m)$ such that
\begin{align*} \begin{split}
    & t^{-H} \ttb{t_n^{(l)}} \supseteq \ttb{t_{m+1}^{(a)}} \cup \ttb{t_{m+1}^{(b)}},\\
    & \ttb{t_{m+1}^{(a)}} \subseteq \ttb{t_n^{(0)}}, \quad
    \ttb{t_{m+1}^{(b)}} \subseteq \ttb{t_n^{(l)}}.
\end{split} \end{align*}
Moreover, $a \le h(t_{m+1}) - h(t_n)$ and $b \le h(t_{m+1}) - h(t_n) + l$. Here, $t$ is the column map $t_N$ for sufficiently large $N$. If $T$ is an admissible limit map, the result also holds if $t$ is replaced with $T$ because $T$ is an extension of $t$.
\end{lem}
\begin{proof} The proof idea for this technical result is quite simple. We assume inductively that some $\tilde{H} \ge 0$ allows us to achieve separation $l$. We also look for a bump, so that some other integer $S \ge 1$ gives us an additional separation of $1$. Letting $H = \tilde{H} + S$, we achieve separation $l + 1$.

Proof by induction. The base case $l = 0$ is established by letting $H = 0$, $m = n - 1$, and $a = b = 0$. For the inductive step, suppose $0 \leq l < h(t_n)-1$, $\tilde{H} \geq 0$, $\tilde{m} \le n + g \, l$, and $0 \le \tilde{a}, \tilde{b} < h(t_{\tilde{m}})$ are such that
\begin{align*} \begin{split}
    t^{-\tilde{H}} \ttb{t_n^{(l)}} & \supseteq \ttb{t_{\tilde{m}+1}^{(\tilde{a})}} \cup \ttb{t_{\tilde{m}+1}^{(\tilde{b})}}
\end{split} \end{align*}
and also $\ttb{t_{\tilde{m}+1}^{(\tilde{a})}} \subseteq \ttb{t_n^{(0)}}$ and $\ttb{t_{\tilde{m}+1}^{(\tilde{b})}} \subseteq \ttb{t_n^{(l)}}$. Since $t$ is bumpy with maximum separation $g$, there is some $m$ with $\tilde{m} < m \le \tilde{m} + g$ such that $t$ has a bump at $m$. Since $\tilde{m} \le n + g \, l$, we have $m \le n + g \, (l + 1)$. By Definition \ref{defn:bump}, there exist integers $k \ge 0$ and $0 \le u, v < h(t_{m+1})$ such that $\ttb{t_{m+1}^{(u)}} \subseteq \ttb{t_m^{(0)}}$, $\ttb{t_{m+1}^{(v)}} \subseteq \ttb{t_m^{(1)}}$, and
\begin{equation*}
    t^{-h(t_m)-k-1} \ttb{t_m^{(1)}} \supseteq \ttb{t_{m+1}^{(u)}} \cup \ttb{t_{m+1}^{(v)}}.
\end{equation*}
Let
\begin{equation*}
    H = \tilde{H} + h(t_m) + k +1, \quad a = \tilde{a} + u, \quad b = \tilde{b} + v.
\end{equation*}
First of all, we need to verify that $\ttb{t_{m+1}^{(a)}}$ and $\ttb{t_{m+1}^{(b)}}$ are valid levels of $t_{m+1}$, i.e., that $a, b < h(t_{m+1})$. 
As discussed in Definition \ref{defn:bump} and Remark \ref{remark:equivalent_bumps}, the levels $\ttb{t_{m+1}^{(u)}}$ and $\ttb{t_{m+1}^{(v)}}$ are not in the last subcolumn, which implies that $0 \leq u, v < h(t_{m+1}) - h(t_m)$. Moreover, $0 \leq \tilde a, \tilde b < h(t_{\tilde m+1}) \leq h(t_{m})$ because $\tilde m < m$. Therefore $0 \leq a, b < h(t_{m+1})$. 
Having finished with this technical detail, let us verify that our assignment for $H$, $a$, and $b$ works. Recall that for any $0 \leq i < h(t_{\tilde{m}+1})$, we have $\ttb{t^{(i)}_{\tilde{m} +1}} \supseteq \ttb{t^{(i)}_{m}}$ because $\tilde{m} +1\le m$. For $a$, we have
\begin{align*} \begin{split}
    t^{-H} \ttb{t_n^{(l+1)}} &= t^{-h(t_m)-k} \lr{t^{-\tilde{H}} \ttb{t_{n}^{(l)}}} \supseteq t^{-h(t_m)-k} \ttb{t_{\tilde{m} + 1}^{(\tilde{a})}}\\
    &\supseteq t^{-h(t_m)-k} \ttb{t_m^{(\tilde a)}} = t^{\tilde{a}} \lr{t^{-h(t_m)-k-1} \ttb{t_m^{(1)}}}
    \supseteq t^{\tilde{a}} \ttb{t_{m+1}^{(u)}} = \ttb{t_{m+1}^{(a)}},
\end{split} \end{align*}
and 
\begin{equation*}
    \ttb{t_{m+1}^{(a)}} = t^{\tilde{a}} \ttb{t_{m+1}^{(u)}} \subseteq t^{\tilde{a}} \ttb{t_m^{(0)}} \subseteq t^{\tilde{a}} \ttb{t_{\tilde{m}+1}^{(0)}} = \ttb{t_{\tilde{m}+1}^{(a)}} \subseteq \ttb{t_n^{(0)}}.
\end{equation*}
After noting that $\ttb{t_n^{(l+1)}}$ is a valid level because $0 \leq l < h(t_n)-1$, the proof for $t^{-H} \ttb{t_n^{(l+1)}} \supseteq \ttb{t_{m+1}^{(b)}} \subseteq \ttb{t_n^{(l+1)}}$ is identical. Since $t_{m+1}^{(a)}$ is contained in $t_n^{(0)}$ and the latter has $h(t_n)-1$ levels of $t_n$ above it, $t_{m+1}^{(a)}$ has at least $h(t_n)-1$ levels of $t_{m+1}$ above it, so that $a < h(t_{m+1}) - (h(t_n) - 1)$. Likewise, since $t_{m+1}^{(b)}$ is contained in $t_n^{(l)}$ and the latter has $h(t_n)-1-l$ levels of $t_{m+1}$ above it.
\end{proof}

\end{appendices}

%%%%% BEGIN ADDITIONAL REFERENCES %%%%%
% These are some additional references I added that might be somewhat related to our discussion, looking at Professor Silva's emails to me. Rauan.
\nocite{weiss2022}
\nocite{ferenczi1997}
\nocite{danilenko2004}
%%%%% END ADDITIONAL REFERENCES %%%%%

\bibliography{ETbib2023-Padic}

\bibliographystyle{plain}

%\vfill\eject
\end{document}